\documentclass[final,hidelinks]{siamart251216}
\usepackage[utf8]{inputenc}
\usepackage{mathtools,amssymb,stmaryrd}
\SetSymbolFont{stmry}{bold}{U}{stmry}{m}{n}
\usepackage{bm,mathrsfs}
\usepackage{graphicx,multirow,booktabs}
\usepackage{version,cases,amscd,latexsym}
\usepackage[caption=false]{subfig}
\usepackage{placeins,float,needspace}
\usepackage{cite}
\allowdisplaybreaks

\newsiamthm{thm}{Theorem}
\newsiamthm{lem}{Lemma}
\newsiamthm{prop}{Proposition}
\newsiamthm{rem}{Remark}
\newsiamremark{defn}{Definition}
\newsiamremark{example}{Example}

\numberwithin{equation}{section}
\numberwithin{figure}{section}
\numberwithin{table}{section}

\newcommand{\vect}[1]{\bm{#1}}
\newcommand{\matr}[1]{\bm{#1}}
\newcommand{\R}{\mathbb{R}}
\newcommand{\dd}{\,\mathrm{d}}
\newcommand{\Id}{\matr{I}}
\newcommand{\idmap}{\vect{\mathrm{id}}}
\DeclareMathOperator{\Div}{div}
\DeclarePairedDelimiter{\norm}{\lVert}{\rVert}
\DeclarePairedDelimiter{\abs}{\lvert}{\rvert}
\DeclarePairedDelimiter{\jump}{\llbracket}{\rrbracket}
\DeclarePairedDelimiterX{\inner}[2]{(}{)}{#1,#2}
\DeclarePairedDelimiterX{\dual}[2]{\langle}{\rangle}{#1,#2}

\newcommand{\vel}{\vect{u}}
\newcommand{\pres}{p}
\newcommand{\curr}{\vect{J}}
\newcommand{\pot}{\phi}
\newcommand{\magfield}{\vect{B}}
\newcommand{\force}{\vect{f}}
\newcommand{\density}{\rho}
\newcommand{\visc}{\mu}
\newcommand{\cond}{\kappa}
\newcommand{\surften}{\gamma}
\newcommand{\stress}{\matr{\sigma}}
\newcommand{\strain}{\matr{D}}

\newcommand{\domain}{\Omega}
\newcommand{\interface}{\Gamma}
\newcommand{\normal}{\vect{\nu}}
\newcommand{\wallnormal}{\vect{n}}
\newcommand{\conormal}{\vect{m}}
\newcommand{\curv}{H}
\newcommand{\surfmap}[1][]{\vect{X}_{\interface#1}}
\newcommand{\surfvel}{\vect{c}}

\newcommand{\sgrad}{\nabla_{\interface}}
\newcommand{\sdiv}{\Div_{\interface}}
\newcommand{\slaplace}{\Delta_{\interface}}

\newcommand{\refdomain}{\widehat{\domain}}

\newcommand{\refgrad}{\nabla_{\widehat{\vect{x}}}}

\newcommand{\ale}{\vect{A}}
\newcommand{\defgrad}{\matr{F}}
\newcommand{\jac}{J}
\newcommand{\meshvel}{\vect{w}}

\newcommand{\piola}[1][t]{\mathcal{P}_{#1}}

\newcommand{\dtpiola}{\partial_t^{\mathrm{M}}}

\newcommand{\Vspace}{\vect{V}}
\newcommand{\Qspace}{Q}
\newcommand{\Xspace}{\vect{X}}
\newcommand{\Yspace}{Y}
\newcommand{\viscform}{a}
\newcommand{\convform}{c}
\newcommand{\energy}{E}

\newcommand{\mesh}{\mathcal{T}}
\newcommand{\faces}{\mathcal{F}}

\newcommand{\Sspace}{S}
\newcommand{\Wspace}{\vect{W}}

\DeclarePairedDelimiter{\avg}{\{\!\{} {\}\!\}}

\headers{Structure-Preserving Two-Phase Magnetohydrodynamics}
{S. Dong, H. Su, Z. Yang, and Q. Zhao}
\title{A Structure-Preserving ALE Finite Element Method with Exact Volume, Mass, and Charge Conservation for Two-Phase Inductionless MHD Flows}
\author{Shitian Dong\thanks{College of Mathematics and System Sciences, Xinjiang University, Urumqi 830046, China (\email{dst8023xd@126.com}).}
\and Haiyan Su\thanks{Corresponding author. College of Mathematics and System Sciences, Xinjiang University, Urumqi 830046, China (\email{shymath@126.com}).}
\and Zongze Yang\thanks{School of Mathematics and Statistics, Northwestern Polytechnical University, Xi'an, Shaanxi, 710072, P.R. China (\email{zongze.yang@nwpu.edu.cn}).}
\and Quan Zhao\thanks{School of Mathematical Sciences, University of Science and Technology of China, 230026 Hefei, Anhui, China (\email{quanzhao@ustc.edu.cn}).}}
\hypersetup{pdftitle={A Structure-Preserving ALE Finite Element Method with Exact Volume, Mass, and Charge Conservation for Two-Phase Inductionless MHD Flows},pdfauthor={Shitian Dong; Haiyan Su; Zongze Yang; Quan Zhao}}
\begin{document}
\maketitle
\begin{abstract}
This article develops an energy-stable, structure-preserving arbitrary Lagrangian--Eulerian (ALE) finite element method for the two-phase inductionless magnetohydrodynamics (IMHD) system that preserves volumes and yields exactly divergence-free velocity and current density at the discrete level.
Within a Piola-type ALE framework, the method combines divergence-conforming element approximations of the velocity and current density, a symmetric interior penalty discontinuous Galerkin (SIPDG) discretization of the viscous term, and a parametric finite element method for the evolving interface. For temporal discretization, we reformulate the Piola-type
ALE material derivative together with the associated
geometric terms and apply a backward Euler approximation,
yielding a linear discretization of these terms
compatible with the kinetic-energy balance. We establish unconditional energy stability for fully discrete scheme, together with exact phase-volume conservation and pointwise divergence-free velocity and current density. Numerical experiments demonstrate the accuracy and conservation properties of the proposed method, as well as the ability to capture complex interface evolution.
\end{abstract}


\section{Introduction}\label{sec:intro}
Two-phase inductionless magnetohydrodynamics (IMHD)
describes the dynamic evolution of immiscible, electrically conducting fluids at low magnetic Reynolds numbers (\(Rm\ll1\)), with the magnetic field induced by fluid motion negligible compared with the imposed field. The governing system couples the incompressible Navier--Stokes equations with Ohm's law and charge conservation through the Lorentz force, together with an interfacial stress balance that incorporates surface tension. Such flows are of central importance in metallurgical processing and energy technologies, including electromagnetic flow control in continuous casting \cite{YuZhu2008}, aluminium electrolysis \cite{WangEtAl2020Aluminium}, liquid-metal batteries \cite{WeberEtAl2017}, and liquid-metal plasma-facing components in fusion reactors \cite{FreeMHD2025}.

A wide variety of numerical methods have been proposed
for two-phase MHD flows, distinguished by whether
the evolving interface is tracked explicitly or
captured implicitly through auxiliary fields.
Interface-capturing approaches include volume-of-fluid
(VOF), level-set, and phase-field methods \cite{WangZhang2024,XuChenZhang2026,XuZhangChen2027,WangLiXiaXu2025}, which represent
the evolving interface through volume fractions,
level-set functions, and phase-field variables, respectively.
Such approaches accommodate large interface deformations
and topological changes without requiring a separate
interface mesh \cite{JanodetEtAl2025,ChenEtAl2026PhaseField}. However, the indirect representation of the interface
can complicate the evaluation of interfacial
geometry and capillary forces, as errors in geometric
reconstruction or interface regularization may compromise
the simulation accuracy of surface-tension-dominated flows
\cite{Popinet2018SurfaceTension,DohertyEtAl2026,ChenEtAl2026PhaseField}.
Parametric interface-tracking methods explicitly represent
the interface by an evolving mesh, providing a geometric
framework for coupling interface motion with phase-volume
and surface-energy balances
\cite{GarckeNuernbergZhao2024Axisymmetric}.

Within explicit interface-tracking approaches, fitted
methods align the bulk mesh with the evolving phase
boundary, so that material discontinuities coincide
with element boundaries.
An arbitrary Lagrangian--Eulerian (ALE) formulation
allows the mesh velocity to differ from
the fluid velocity, providing flexibility to control
mesh distortion.
Duan et al. \cite{DuanLiYang2022} developed a linearized, energy-diminishing
ALE finite element method for two-phase Navier--Stokes flow.
Optimal convergence results have been established for
isoparametric ALE finite elements applied to parabolic equations
on evolving domains \cite{LiXiaYang2023} and for ALE interface
tracking of two-phase Navier--Stokes flow without surface tension
\cite{LiMaQiu2026}.
For moving contact lines, Zhao et al.
\cite{ZhaoRen2020ContactLine} coupled parametric interface
evolution with finite element approximations on moving fitted
bulk meshes, incorporating the dynamic contact-angle condition
in the interface weak formulation.
Hu et al. \cite{HuLeiLiTang2026} combined tangential interface
motion with minimal-deformation-rate mesh motion to obtain
an energy-dissipating ALE method for free-surface flows
with moving contact lines.
Lei et al. \cite{LeiZhengZhu2026} introduced a compensated
tangential velocity to redistribute boundary nodes while
maintaining energy stability in capillary free-boundary flows.
In MHD applications, Gerbeau et al.
\cite{GerbeauEtAl2004Aluminium} employed stabilized
ALE finite elements to simulate the coupled evolution
of fluid interfaces and electromagnetic fields
in aluminium reduction cells. Moreover, Flueck et al.
\cite{FlueckEtAl2010} combined level-set interface
evolution with tetrahedral mesh deformation and
solution interpolation to maintain a fitted discretization.
At low magnetic Reynolds numbers, Righolt et al. \cite{RigholtEtAl2016}
combined moving-mesh finite-volume interface tracking
with an electric-potential formulation for free-surface
flows.
Related ALE finite element simulations of induction
melting have been validated against measured
free-surface profiles and magnetic fields
\cite{GarciaMichelenaEtAl2025}. For two-phase ferrofluid flows,
Wang et al. \cite{WangXiaXuYang2026Ferrofluid}
developed a sharp-interface model and an ALE
finite element method with parametric interface tracking.

In recent years, structure-preserving numerical methods have attracted considerable attention owing to the preservation of fundamental conservation laws at the discrete level, while for sharp-interface two-phase flows the evolving geometry complicates the consistent discretization of bulk transport and interfacial energy exchange, rendering the design of structure-preserving and energy-stable schemes particularly challenging. For simulating multiphase flows,
Owkes et al. \cite{OwkesDesjardins2017}
developed an unsplit semi-Lagrangian geometric VOF
method that conserves mass and momentum through
consistent transport fluxes.
The parametric finite element methods have achieved
exact surfactant mass conservation for moving contact
lines with soluble surfactants \cite{ZhaoRenZhang2021Surfactants}
and fully discrete energy stability and phase-volume
conservation for two-phase Navier--Stokes flow using
both fitted and unfitted approaches
\cite{GarckeNuernbergZhao2023},
with the stable ALE formulation subsequently extended
to reactive semi-permeable interfaces
\cite{ShiXuZhangZhao2026}. Further developments include volume-preserving
higher-order time discretizations for two-phase
Stokes flow \cite{GarckeTrautweinZhang2026}, unified energy-stable fitted and unfitted approximations
for fluidic biomembranes
\cite{GarckeNuernbergZhao2026Biomembranes},
and mass-conserving ALE finite volume methods
for viscoelastic two-phase flows
\cite{GuventurkSahin2026}.
Several finite element formulations have been developed
to preserve divergence constraints at the discrete level,
including exactly divergence-free ALE--HDG
methods on affine simplicial meshes
\cite{Fu2020ALEHDG}, divergence-free Stokes
discretizations on curved and unfitted meshes
\cite{LiSuZhangZheng2026,NeilanOlshanskiiVonWahl2026},
and nonlinear monolithic
Piola-type ALE--HDG schemes with globally
divergence-free velocities for fluid--structure
interaction \cite{LiuXie2026}.
For compressible ideal MHD, Mao et al. \cite{MaoXi2026}
developed a high-order ALE method that preserves
magnetic helicity and the divergence-free constraint
on the magnetic field. More recently, Li et al. \cite{LiSongSuZhang2026}
developed a high-order isoparametric Lagrangian finite element method
for variable-density IMHD without surface tension,
with exact discrete charge conservation and energy stability.

Despite these advances, the development of a unified energy-stable and structure-preserving ALE method for two-phase IMHD system with surface tension remains insufficiently explored. Inspired by
\cite{LiuXie2026} and
\cite{GarckeNuernbergZhao2023},
we develop an energy-stable, structure-preserving, fully discrete ALE finite element method
for two-phase IMHD equations with unmatched densities and
surface tension.
The main contributions are as follows:
\begin{itemize}
	\item
	Building on the Piola-type ALE formulation, we construct
	a fully discrete scheme that preserves the divergence-free
	constraints for both the velocity and current density exactly,
	coupling
	$H(\mathrm{div})$-conforming finite element approximations
	of both fields, a SIPDG discretization of the viscous term,
	a density-weighted Temam form for the convective term,
	and a parametric finite element method for the evolving
	interface.
	
	\item
	By reformulating the inertial terms together with
	the geometric terms arising from the Piola transformation,
	we construct a linear discretization of these terms
	compatible with the density-weighted kinetic-energy balance,
	establish the consistency of the time approximations on the
	discrete ALE geometry, and prove unconditional energy stability
	for the fully discrete scheme.
	
	\item
	Incorporating the time-weighted normal into the parametric
	interface update, we achieve exact phase-volume
	conservation, which, for phasewise constant densities,
	also implies conservation of phase masses and total mass.
\end{itemize}

The remainder of this paper is organized as follows.
In Section~\ref{sec:Cts}, we give the two-phase
IMHD model and derive the corresponding Piola-type
ALE weak formulation.
Section~\ref{sec:fully-discrete} develops the fully discrete
ALE method and proves unconditional energy stability.
Numerical experiments in Section~\ref{sec:numerical}
assess the accuracy and conservation properties
of the proposed method.

\begingroup
\setlength{\abovedisplayskip}{7pt plus 2pt minus 3pt}
\setlength{\belowdisplayskip}{7pt plus 2pt minus 3pt}
\setlength{\belowdisplayshortskip}{4pt plus 2pt minus 2pt}
\section{Continuous problem\label{sec:Cts}}
This paper investigates the two-phase IMHD system in a fixed bounded Lipschitz domain \(\domain\subset\R^d\), \(d\in\{2,3\}\), with the boundary $\partial\domain=\overline{\interface_1}\cup\overline{\interface_2}$. Within this domain lie two incompressible, immiscible conducting fluids that occupy respectively the time-dependent open subdomains \(\domain_-(t)\) and \(\domain_+(t)\) separated by an evolving interface \(\interface(t)\), i.e.,
\[
\domain=\domain_-(t)\cup\interface(t)\cup\domain_+(t),
\qquad
\interface(t)=\overline{\domain_-(t)}\cap\overline{\domain_+(t)},
\]
see Figure~\ref{fig:model-domains}. The interface $\interface(t)$
is parameterized by
$
\surfmap(\cdot,t):\Upsilon\to\R^d,$
with $
\interface(t)=\surfmap(\Upsilon,t),
$
where $\Upsilon$ is a fixed reference manifold. The associated
interface velocity is defined by
\[
\surfvel\bigl(\surfmap(\vect{\rho},t),t\bigr)
=\partial_t\surfmap(\vect{\rho},t),
\qquad
(\vect{\rho},t)\in\Upsilon\times[0,T].
\]
We denote by $\normal$ the unit normal on $\interface(t)$
pointing from $\domain_-(t)$ into $\domain_+(t)$.
The mean curvature is defined by
\[
\curv=-\sdiv\normal
\qquad\text{on }\interface(t),
\]
where $\sdiv$ denotes the surface divergence. Thus,
$\curv=-(d-1)$ on the unit sphere with the outward orientation.
The fluid velocity $\vel: \domain\times[0,T]\to\mathbb R^d$, the current density $\curr: \domain\times[0,T]\to\mathbb R^d$, the pressure $\pres: \domain\times[0,T]\to\mathbb R$, and the electric potential $\pot: \domain\times[0,T]\to\mathbb R$ satisfy the following IMHD
equations within each subdomain $\domain_\pm(t)$ for $0<t\leq T$:
\begingroup
\newlength{\ctsmodellhswidth}
\newlength{\ctsmodelrhswidth}
\newlength{\ctsmodelwherewidth}
\settowidth{\ctsmodellhswidth}{$\displaystyle
  \density_\pm\bigl(\partial_t\vel+(\vel\cdot\nabla)\vel\bigr)
  -\Div\stress(\vel,\pres)-\curr\times\magfield$}
\settowidth{\ctsmodelrhswidth}{$\displaystyle-\surften\curv\normal,$}
\settowidth{\ctsmodelwherewidth}{$\displaystyle\text{on }\partial\interface(t),$}
\newcommand{\ctsmodellhs}[1]{\mathmakebox[\ctsmodellhswidth][r]{#1}}
\newcommand{\ctsmodelrhs}[1]{\mathmakebox[\ctsmodelrhswidth][l]{#1}}
\newcommand{\ctsmodelwhere}[1]{\mathmakebox[\ctsmodelwherewidth][l]{#1}}
\begin{subequations}\label{eq:cts-strong}
	\begin{alignat}{2}
		\ctsmodellhs{\density\bigl(\partial_t\vel+(\vel\cdot\nabla)\vel\bigr)
		-\Div\stress(\vel,\pres)-\curr\times\magfield}
		&=\ctsmodelrhs{\density\force,}
		&\qquad&\ctsmodelwhere{\text{in }\domain_\pm(t),}
		\label{eq:cts-momentum}\\*
		\ctsmodellhs{\Div\vel}&=\ctsmodelrhs{0,}
		&\qquad&\ctsmodelwhere{\text{in }\domain_\pm(t),}
		\label{eq:cts-incompressibility}\\*
		\ctsmodellhs{\cond^{-1}\curr+\nabla\pot-\vel\times\magfield}
		&=\ctsmodelrhs{0,}
		&\qquad&\ctsmodelwhere{\text{in }\domain_\pm(t),}
		\label{eq:cts-ohm}\\*
		\ctsmodellhs{\Div\curr}&=\ctsmodelrhs{0,}
		&\qquad&\ctsmodelwhere{\text{in }\domain_\pm(t),}
		\label{eq:cts-charge}
	\end{alignat}
\end{subequations}
together with the following jump conditions across the interface $\interface(t)$:
\begin{subequations}\label{eq:cts-interface}
	\begin{alignat}{2}
		\ctsmodellhs{\jump{\vel}}&=\ctsmodelrhs{\vect{0},}
		&\qquad&\ctsmodelwhere{\text{on }\interface(t),}
		\label{eq:cts-velocity-continuity}\\*
		\ctsmodellhs{\surfvel\cdot\normal}&=\ctsmodelrhs{\vel\cdot\normal,}
		&\qquad&\ctsmodelwhere{\text{on }\interface(t),}
		\label{eq:cts-kinematic}\\*
		\ctsmodellhs{\jump{\stress(\vel,\pres)\normal}}&=\ctsmodelrhs{\surften\curv\normal,}
		&\qquad&\ctsmodelwhere{\text{on }\interface(t),}
		\label{eq:cts-traction}\\*
		\ctsmodellhs{\jump{\curr\cdot\normal}}&=\ctsmodelrhs{0,}
		&\qquad&\ctsmodelwhere{\text{on }\interface(t),}
		\label{eq:cts-current-continuity}\\*
		\ctsmodellhs{\jump{\pot}}&=\ctsmodelrhs{0,}
		&\qquad&\ctsmodelwhere{\text{on }\interface(t),}
		\label{eq:cts-electric-interface}
	\end{alignat}
\end{subequations}
where $\surften>0$
is the surface tension coefficient, and
$\jump{a}=a_-|_{\interface(t)}-a_+|_{\interface(t)}$.
The density $\density$, dynamic viscosity $\visc$,
and electrical conductivity $\cond$ are positive
phasewise constants:
\unskip\nobreak\begin{equation}\label{eq:cts-coefficients}
	\vartheta=\vartheta_-\chi_{\domain_-(t)}
	+\vartheta_+\chi_{\domain_+(t)},
	\qquad \vartheta\in\{\density,\visc,\cond\},
\end{equation}
where $\chi_D$ is the characteristic function of $D$. The stress tensor is defined by
\begin{equation}\label{eq:cts-stress}
	\stress(\vel,\pres)=2\visc\strain(\vel)-\pres\Id,
	\qquad
	\strain(\vel)=\frac12\bigl(\nabla\vel+(\nabla\vel)^\top\bigr),
\end{equation}
with $\Id$ the identity
matrix. $\magfield$ is the prescribed
magnetic field and $\force$ is the body force. Additionally, the corresponding boundary and initial conditions  read:
\begin{subequations}\label{eq:cts-boundary}
	\begin{alignat}{2}
		\ctsmodellhs{\vel}&=\ctsmodelrhs{\vect{0},}
		&\qquad&\ctsmodelwhere{\text{on }\interface_1,}\label{eq:cts-no-slip}\\*
		\ctsmodellhs{\vel\cdot\wallnormal=0,
		\quad\stress(\vel,\pres)\wallnormal\cdot\bm\tau}&=\ctsmodelrhs{0,}
		&\qquad&\ctsmodelwhere{\text{on }\interface_2,}\label{eq:cts-free-slip}\\*
		\ctsmodellhs{\curr\cdot\wallnormal}&=\ctsmodelrhs{0,}
		&\qquad&\ctsmodelwhere{\text{on }\partial\domain,}\label{eq:cts-insulation}\\*
		\ctsmodellhs{\vel(\cdot,0)}&=\ctsmodelrhs{\vel^0}
		&\qquad&\ctsmodelwhere{\text{in }\domain(0),}
	\end{alignat}
\end{subequations}
\endgroup
where $\wallnormal$ is the outward
unit normal and $\bm\tau$ any unit tangent vector on $\partial\domain$.
For unified analysis across two- and three-dimensional configurations, we embed two-dimensional variables into three-dimensional vector form; that is, any vector \(\bm\vartheta\in\{\vel,\curr,\force\}\) reads \(\bm\vartheta\)=\((\vartheta_1(x),\vartheta_2(x),0)\). The applied magnetic field, however, is \(\magfield=(0,0,B_3(x))\). Throughout, boldface symbols denote vector-valued functions and function
spaces.
\begin{figure}[htbp]
	\centering
	\includegraphics[width=0.32\textwidth]
	{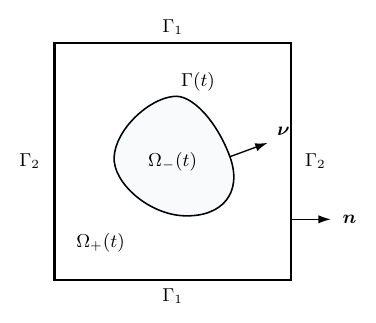}
	\caption{Two-dimensional phase partition with a closed interface.}
	\label{fig:model-domains}
\end{figure}

To describe the evolving phase geometry, we take
$\refdomain:=\domain(0)$ and $\refdomain_\pm:=\domain_\pm(0)$
as the reference configuration. For notational convenience, we retain $\domain(t)$ to denote
the current ALE configuration, although the physical domain
is fixed and $\domain(t)=\domain$ for all $t\in[0,T]$.
We introduce an ALE mapping
$\ale(\cdot,t):\refdomain\to\domain(t), \widehat{\vect{x}} \mapsto \vect{x} = \ale(\widehat{\vect{x}},t)$
satisfying $\ale(\cdot,0)=\idmap$ and
$\ale(\refdomain_\pm,t)=\domain_\pm(t)$,
and define the associated domain velocity, deformation gradient and
Jacobian determinant by
\begin{equation}\label{eq:cts-mesh-velocity}
	\meshvel(\vect{x},t)
	:=
	(\partial_t\ale)
	\bigl(\ale^{-1}(\vect{x},t),t\bigr), \ \defgrad\bigl(\widehat{\vect{x}},t\bigr):=\refgrad\ale\bigl(\widehat{\vect{x}},t\bigr),
	\ \jac_{\ale}\bigl(\widehat{\vect{x}},t\bigr):=\det(\defgrad\bigl(\widehat{\vect{x}},t\bigr)).
\end{equation}
We assume that
$\ale\in C^1([0,T];\bm C^1(\overline{\refdomain}))$
and that, for every $t\in[0,T]$, $\ale(\cdot,t)$ is an
orientation-preserving diffeomorphism from $\refdomain$
onto $\domain(t)$, and the inverse mapping $\ale^{-1}\in C^1([0,T];\bm C^1(\overline{\domain}))$. With $\vect{x}=\ale(\widehat{\vect{x}},t)$,
the chain rule and Jacobi's formula give
\unskip\nobreak\begin{subequations}\label{eq:cts-ale-identities}
	\begin{align}
		&\partial_t\defgrad(\widehat{\vect{x}},t)
		=\refgrad(\partial_t\ale)(\widehat{\vect{x}},t)
		=\nabla\meshvel(\vect{x},t)\,
		\defgrad(\widehat{\vect{x}},t),
		\label{eq:cts-deformation-evolution}\\
		&\partial_t\jac_{\ale}(\widehat{\vect{x}},t)
		=\jac_{\ale}(\widehat{\vect{x}},t)\,
		\defgrad(\widehat{\vect{x}},t)^{-\top}
		:\partial_t\defgrad(\widehat{\vect{x}},t)
		=\jac_{\ale}(\widehat{\vect{x}},t)\,
		\nabla\cdot\meshvel(\vect{x},t),
		\label{eq:cts-jacobian-evolution}
	\end{align}
\end{subequations}
where
$\matr{C}:\matr{D}:=\sum_{i,j=1}^{d}C_{ij}D_{ij}$
denotes the Frobenius inner product of
$\matr{C},\matr{D}\in\R^{d\times d}$.
The domain velocity $\meshvel$ satisfies the geometric compatibility
conditions
\begin{equation}\label{eq:cts-mesh-compatibility}
	\meshvel\cdot\normal
	=\surfvel\cdot\normal
	=\vel\cdot\normal
	\quad\text{on }\interface(t),
	\qquad
	\meshvel\cdot\wallnormal=0
	\quad\text{on }\partial\domain.
\end{equation}
For a bulk domain or an interface $D$, we use the standard spaces $L^2(D)$
and $H^1(D)$, equipped with the corresponding standard norms, together with the divergence-conforming space
\[
\bm H(\Div;\domain(t))
:=
\left\{
\vect v\in\bm L^2(\domain(t)):
\nabla\cdot\vect v\in L^2(\domain(t))
\right\}.
\]
The bulk and interface inner products are
\[
\inner{f}{g}_{\domain(t)}
:=
\sum_{i\in\{-,+\}}
\int_{\domain_i(t)}fg\,\mathrm dx,
\qquad
\dual{f}{g}_{\interface(t)}
:=
\int_{\interface(t)}fg\,\mathrm ds.
\]
 
To transfer $\bm{H}(\Div)$ fields between the reference and current
configurations while preserving normal fluxes, we define the
contravariant Piola transform and give the material derivative and the associated transport identities \cite{LiuXie2026}.

\begin{defn}[ALE--Piola transform]\label{def:cts-piola}
	Under the preceding assumptions on the ALE mapping $\ale$, assume additionally
	that
	$\jac_{\ale}^{-1}\in
	L^\infty(0,T;L^\infty(\refdomain))$.
	For
	$\widehat{\vect{v}}(\widehat{\vect{x}},t)\in
	L^\infty(0,T;\bm{H}(\Div;\refdomain))$,
	define $\vect{v}(\vect{x},t)\in\bm{H}(\Div;\domain(t))$
	by
	\begin{equation}\label{eq:cts-piola}
		\vect{v}(\vect{x},t)
		:=\piola(\widehat{\vect{v}})\circ\ale^{-1}(\vect{x},t),
		\qquad
		\piola(\widehat{\vect{v}})
		:=\jac_{\ale}^{-1}\defgrad\widehat{\vect{v}},
	\end{equation}
	then the Piola identity holds:
	\begin{equation}\label{eq:cts-piola-div}
		\nabla\cdot\vect{v}(\vect{x},t)
		=
		\left[
		\jac_{\ale}^{-1}
		\bigl(\refgrad\cdot\widehat{\vect{v}}\bigr)
		\right]\circ\ale^{-1}(\vect{x},t).
	\end{equation}
\end{defn}
For each fixed $t\in[0,T]$, the mapping
$\widehat{\vect v}\mapsto\vect v$ defined
in~\eqref{eq:cts-piola} is a bounded linear isomorphism
from $\bm H(\Div;\refdomain)$ onto
$\bm H(\Div;\domain(t))$
\cite[Section~2.3]{RognesKirbyLogg2009}.
Consequently,
\begin{equation}\label{eq:cts-piola-space}
	\bm H(\Div;\domain(t))
	=
	\left\{
	\piola(\widehat{\vect v})
	\circ\ale^{-1}(\cdot,t)
	:
	\widehat{\vect v}\in
	\bm H(\Div;\refdomain)
	\right\}.
\end{equation}
For $\widehat{\vect v}\in
H^1(0,T;\bm H(\Div;\refdomain))$, let
$\vect v=\piola(\widehat{\vect v})\circ\ale^{-1}$.
The Piola-type ALE material derivative is defined by
\begin{equation}\label{eq:cts-time-derivatives}
\dtpiola\vect v
:=
\piola(\partial_t\widehat{\vect v})
\circ\ale^{-1}
=
\left(
\jac_{\ale}^{-1}\defgrad
\partial_t\widehat{\vect v}
\right)\circ\ale^{-1}.
\end{equation}
Time differentiation of
$\vect v\circ\ale
=\jac_{\ale}^{-1}\defgrad\widehat{\vect v}$
in $\bm L^2(\refdomain)$, together with
\eqref{eq:cts-ale-identities} and the weak chain rule,
yields the Eulerian expression
\begin{equation}\label{eq:cts-piola-derivative}
	\dtpiola\vect{v}
	=\partial_t\vect{v}
	+(\meshvel\cdot\nabla)\vect{v}
	-(\nabla\meshvel)\vect{v}
	+(\nabla\cdot\meshvel)\vect{v},
\end{equation}
where $\meshvel$ is defined by (\ref{eq:cts-mesh-velocity}) and the identity holds
in the weak sense in space and time under the stated
regularity assumptions.
\begin{lem}[Reynolds transport formulas]
	\label{lem:cts-piola-transport}
	Let $\vect z$ and $\vect v$ be the Piola transforms of reference fields
	$\widehat{\vect z},\widehat{\vect v}\in
	H^1(0,T;\bm H(\Div;\refdomain))$, with $\meshvel$ denoting the domain
	velocity defined by \eqref{eq:cts-mesh-velocity}. The following equation holds:
	\begin{equation}\label{eq:cts-transport}
		\begin{aligned}
			\frac{\mathrm d}{\mathrm dt}
			\inner{\vect{z}}{\vect{v}}_{\domain(t)}
			={}&
			\inner{\dtpiola\vect{z}}{\vect{v}}_{\domain(t)}
			+\inner{\vect{z}}{\dtpiola\vect{v}}_{\domain(t)}
			+\inner*{
				\bigl[
				\nabla\meshvel+(\nabla\meshvel)^\top
				-(\nabla\cdot\meshvel)\Id
				\bigr]\vect{z}
			}{\vect{v}}_{\domain(t)}
			\\
			={}&
			\inner*{
				\partial_t\vect{z}
				+(\meshvel\cdot\nabla)\vect{z}
			}{\vect{v}}_{\domain(t)}
			+\inner*{\vect{z}}{
				\partial_t\vect{v}
				+(\meshvel\cdot\nabla)\vect{v}
				+(\nabla\cdot\meshvel)\vect{v}
			}_{\domain(t)}.
		\end{aligned}
	\end{equation}
	If $\dtpiola\vect{v}=\vect{0}$, the above identity reduces to
	\begin{equation}\label{eq:cts-transport-fixed-test}
		\begin{aligned}
		\frac{\mathrm d}{\mathrm dt}
		\inner{\vect{z}}{\vect{v}}_{\domain(t)}
		={}&
		\inner{\dtpiola\vect{z}}{\vect{v}}_{\domain(t)}
		+\inner*{
			\bigl[
			\nabla\meshvel+(\nabla\meshvel)^\top
			-(\nabla\cdot\meshvel)\Id
			\bigr]\vect{z}
		}{\vect{v}}_{\domain(t)}
		\\
		={}&
		\inner*{
			\partial_t\vect{z}
			+(\meshvel\cdot\nabla)\vect{z}
			+(\nabla\meshvel)^\top\vect{z}
		}{\vect{v}}_{\domain(t)}.
		\end{aligned}
	\end{equation}
\end{lem}
\begin{lem}[Time and convection identities]
	\label{lem:cts-inertial-identities}
	For $\vect z,\vect v\in
	H^1(0,T;\bm H^1(\domain(t)))$
	and the domain velocity $\meshvel$ defined by
	\eqref{eq:cts-mesh-velocity}
	satisfying $\nabla\cdot\vect z=0$ in $\domain(t)$,
	$(\vect z-\meshvel)\cdot\normal=0$ on $\interface(t)$,
	and $(\vect z-\meshvel)\cdot\wallnormal=0$
	on $\partial\domain$, the following identity holds:
	\begin{equation}\label{eq:cts-inertia-nonconservative}
		\begin{aligned}
			\inner*{
				\density\bigl[
				\partial_t\vect{z}
				+(\vect{z}\cdot\nabla)\vect{z}
				\bigr]
			}{\vect{v}}_{\domain(t)}
			={}&
			\inner*{
				\density\bigl[
				\dtpiola\vect{z}
				+(\nabla\meshvel)\vect{z}
				-\tfrac12(\nabla\cdot\meshvel)\vect{z}
				\bigr]
			}{\vect{v}}_{\domain(t)}
			\\
			&+\frac12\inner*{
				\density\bigl[
				(\nabla\vect{z})^\top\vect{v}
				-(\nabla\vect{v})^\top\vect{z}
				\bigr]
			}{\vect{z}-\meshvel}_{\domain(t)}.
		\end{aligned}
	\end{equation}
	If $\dtpiola\vect{v}=\vect{0}$, the above identity reduces to
	\begin{gather}
		\hspace{3em}\begin{aligned}
			\inner*{
				\density\bigl[
				\partial_t\vect{z}
				+(\vect{z}\cdot\nabla)\vect{z}
				\bigr]
			}{\vect{v}}_{\domain(t)}
			={}&
			\frac{\mathrm d}{\mathrm dt}
			\inner{\density\vect{z}}{\vect{v}}_{\domain(t)}
			-\inner*{
				\density\bigl[
				(\nabla\meshvel)^\top\vect{z}
				-\tfrac12(\nabla\cdot\meshvel)\vect{z}
				\bigr]
			}{\vect{v}}_{\domain(t)}
			\\
			&+\frac12\inner*{
				\density\bigl[
				(\nabla\vect{z})^\top\vect{v}
				-(\nabla\vect{v})^\top\vect{z}
				\bigr]
			}{\vect{z}-\meshvel}_{\domain(t)}.
		\end{aligned}
	\label{eq:cts-inertia-conservative}
\end{gather}
\end{lem}

Since tangential motion merely reparametrizes the interface without changing its geometry, the interface evolution is governed solely by the normal component of the fluid velocity. To exploit this tangential freedom for interface mesh quality control, we adopt the Barrett--Garcke--N\"urnberg (BGN) parametric finite element formulation~\cite{BGNNavierStokes}, built on the kinematic condition and the curvature identity:
\begin{subequations}\label{eq:cts-curvature}
	\begin{alignat}{2}
		&\surfvel\cdot\normal
		=\vel\cdot\normal,
		&\qquad&\text{on }\interface(t),
		\label{eq:cts-bgn-kinematic}\\
		&\curv\normal
		=\slaplace\idmap,
		&\qquad&\text{on }\interface(t),
		\label{eq:cts-curvature-identity}
	\end{alignat}
\end{subequations}
where $\slaplace$ denotes the Laplace--Beltrami operator, and
$\idmap$ is the identity map.
To state the weak formulation, define the Sobolev spaces in the bulk domain \(\domain(t)\) and on the interface \(\interface(t)\):
\begin{equation*}\label{eq:cts-spaces}
	\begin{aligned}
		&\Sspace(t)
		:=H^1(\interface(t)), \ \Wspace(t):=\bm{H}^1(\interface(t)),\\
		&\Vspace(t)
		:=\bm{H}^1(\domain(t)), \ \Xspace(t):=\bm{H}(\Div;\domain(t)),\\
		&\Vspace_0(t)
		:=\left\{
		\vect{v}\in\Vspace(t),\
		\vect{v}=\vect{0}\text{ on }\interface_1,\
		\vect{v}\cdot\wallnormal=0\text{ on }\interface_2
		\right\},\\
		&\Xspace_0(t)
		:=\left\{
		\vect{K}\in\Xspace(t),\
		\vect{K}\cdot\wallnormal=0
		\text{ on }\partial\domain
		\right\},\\
		&\Qspace(t)
		:=\left\{
		q\in L^2(\domain(t)),\
		\inner{q}{1}_{\domain(t)}=0
		\right\},\\
		&\Yspace(t)
		:=\left\{
		\varphi\in L^2(\domain(t)),\
		\inner{\varphi}{1}_{\domain(t)}=0
		\right\}.
	\end{aligned}
\end{equation*}
For $\vect\beta\in\vect L^3(\Omega(t))$, $\vect z,\vect v\in\Vspace(t)$,
define the bilinear and convective trilinear forms by
\begin{equation*}\label{eq:cts-forms}
	\begin{aligned}
		&\viscform(\visc;\vect{z},\vect{v})_{\domain(t)}
		:=\inner{2\visc\strain(\vect{z})}
		{\strain(\vect{v})}_{\domain(t)},\\
		&\convform(\density;\vect{\beta},\vect{z},\vect{v})_{\domain(t)}
		:=\frac12
		\inner{\density(\vect{\beta}\cdot\nabla)\vect{z}}
		{\vect{v}}_{\domain(t)}
		-\frac12
		\inner{\density(\vect{\beta}\cdot\nabla)\vect{v}}
		{\vect{z}}_{\domain(t)}.
	\end{aligned}
\end{equation*}
The convective form is skew-symmetric in the last two
arguments.

Applying Lemma~\ref{lem:cts-inertial-identities}, we obtain the following
ALE--Piola weak formulation for the two-phase IMHD system: Given $\interface(0)=\interface_0, \vel(\cdot, 0)=\vel^0,$ for every $t\in(0,T]$, find
$
(\vel,\pres,\curr,\pot, \surfvel, \curv)\in
\Vspace_0(t)\times\Qspace(t)\times
\Xspace_0(t)\times\Yspace(t)\times\Wspace(t)\times\Sspace(t)
$
such that
\begin{subequations}\label{eq:cts-weak}
	\makeatletter
	\@fleqntrue
	\@mathmargin=3.8em\relax
	\makeatother
	\setlength{\jot}{1.5pt}
	\begin{gather}
		\begin{aligned}[c]
		&\inner*{\density(\dtpiola\vel+(\nabla\meshvel)\vel
			-\frac12(\Div\meshvel)\vel)}{\vect{v}}_{\domain(t)}
		+\convform(\density;\vel-\meshvel,\vel,\vect{v})_{\domain(t)}
		\\
		&\hspace{0.4em}+\viscform(\visc;\vel,\vect{v})_{\domain(t)}
		-\inner{\pres}{\Div\vect{v}}_{\domain(t)}
		-\inner{\curr\times\magfield}{\vect{v}}_{\domain(t)}
		\\
		&\hspace{0.4em}-\surften\dual{\curv\normal}{\vect{v}}_{\interface(t)}
		=\inner{\density\force}{\vect{v}}_{\domain(t)},
		\end{aligned}
		\label{eq:cts-weak-momentum}\\*
		\inner{\Div\vel}{q}_{\domain(t)}=0,
		\label{eq:cts-weak-divu}\\
		\inner{\cond^{-1}\curr}{\vect{K}}_{\domain(t)}
		-\inner{\pot}{\Div\vect{K}}_{\domain(t)}
		-\inner{\vel\times\magfield}{\vect{K}}_{\domain(t)}=0,
		\label{eq:cts-weak-ohm}\\*
		\inner{\Div\curr}{\varphi}_{\domain(t)}=0,
		\label{eq:cts-weak-divj}\\
		\dual{(\surfvel-\vel)\cdot\normal}{\zeta}_{\interface(t)}=0,
		\label{eq:cts-weak-kinematic}\\*
		\dual{\curv\normal}{\vect{\eta}}_{\interface(t)}
		+\dual{\sgrad\idmap}{\sgrad\vect{\eta}}_{\interface(t)}
		=0,
		\label{eq:cts-weak-curvature}
	\end{gather}
\end{subequations}
for all
$(\vect{v},q,\vect{K},\varphi, \vect{\eta}, \zeta)\in
\Vspace_0(t)\times\Qspace(t)\times
\Xspace_0(t)\times\Yspace(t)\times\Wspace(t)\times\Sspace(t)$.
The energy consists of fluid kinetic energy and interface energy:
\begin{equation}\label{eq:cts-energy}
 \energy(t)=\frac12\norm{\density^{1/2}\vel}_{L^2(\domain(t))}^2
                +\surften\abs{\interface(t)}.
\end{equation}

\begin{thm}\label{thm:cts-energy}
Let $(\vel,\pres,\curr,\pot, \surfvel, \curv)$ be a sufficiently smooth solution of the system \eqref{eq:cts-weak}. The following energy law holds:
\begin{equation}\label{eq:cts-energy-rate}
 \frac{\mathrm d}{\mathrm dt}\energy(t)
  +\norm{(2\visc)^{1/2}\strain(\vel)}_{L^2(\domain(t))}^2
  +\norm{\cond^{-1/2}\curr}_{L^2(\domain(t))}^2
 =\inner{\density\force}{\vel}_{\domain(t)}.
\end{equation}
\end{thm}

\begin{proof}
	For any $t\in (0,T]$, taking $(\vect{v},q,\vect{K},\varphi)
	=(\vel,\pres,\curr,\pot)$ in the equations \eqref{eq:cts-weak}, applying \eqref{eq:cts-transport} separately in the two phases and $\inner{\curr\times\magfield}{\vel}_{\domain(t)}
	=-\inner{\vel\times\magfield}{\curr}_{\domain(t)}$, we obtain 
	\begin{equation}\label{eq:cts-kinetic-balance}
		\begin{aligned}
			&\frac12\frac{\mathrm d}{\mathrm dt}
			\norm{\density^{1/2}\vel}_{L^2(\domain(t))}^2
			+\norm{(2\visc)^{1/2}\strain(\vel)}_{L^2(\domain(t))}^2
			+\norm{\cond^{-1/2}\curr}_{L^2(\domain(t))}^2
			\\
            &\quad-\surften\dual{\curv\normal}{\vel}_{\interface(t)}
			=\inner{\density\force}{\vel}_{\domain(t)}.
		\end{aligned}
	\end{equation}
	The surface transport formula gives
	\[
	\frac{\mathrm d}{\mathrm dt}\abs{\interface(t)}
	=\int_{\interface(t)}\sdiv\surfvel\dd s
	=\dual{\sgrad\idmap}{\sgrad\surfvel}_{\interface(t)}.
	\]
	Testing~\eqref{eq:cts-weak-curvature} with
	$\vect{\eta}=\surfvel$ and \eqref{eq:cts-weak-kinematic} with
	$\zeta=\curv$ therefore yields
	\begin{equation}\label{eq:cts-area-transport}
		\frac{\mathrm d}{\mathrm dt}\abs{\interface(t)}
		=-\dual{\curv\normal}{\vel}_{\interface(t)}.
	\end{equation}
	Combining~\eqref{eq:cts-kinetic-balance} with
	\eqref{eq:cts-area-transport}
	proves~\eqref{eq:cts-energy-rate}.
\end{proof}

\begin{rem}
	\label{rem:cts-energy-volume}
	In the absence of external forcing, the energy law
	\eqref{eq:cts-energy-rate} implies
	$\energy(t)\leq\energy(0)$. Moreover,
	the phase-volume conservation follows from Reynolds'
	transport theorem and \eqref{eq:cts-weak-kinematic}
	with $\zeta=1$:
	\begin{equation}\label{eq:cts-volume}
		\frac{\mathrm d}{\mathrm dt}\abs{\domain_-(t)}
		=\int_{\interface(t)}\surfvel\cdot\normal\dd s
		=\int_{\interface(t)}\vel\cdot\normal\dd s
		=\int_{\domain_-(t)}\nabla\cdot\vel\dd x
		=0.
	\end{equation}
\end{rem}

\section{Fully discrete ALE method and structure-preserving analysis}\label{sec:fully-discrete}
This section develops a fully discrete ALE finite element
method with exactly divergence-free velocity and current
density. We establish consistency of the time approximations,
exact phase-volume conservation, and unconditional energy stability.

\subsection{Discrete geometry and Piola transport}\label{subsec:fd-geometry}
The time interval $[0,T]$ is divided into $N$ uniform subintervals
of length $\tau:=T/N$, with $t_n:=n\tau$, $n=0,\ldots,N$.
Let \(\domain_h^0\) be a polygonal (\(d=2\)) or polyhedral (\(d=3\)) approximation of \(\domain(0)\), with a conforming mesh $\mesh_h^0$ of triangles or tetrahedra
fitted to a piecewise linear interface $\interface_h^0$
that approximates $\interface(0)$ and separates
$\domain_h^0$ into the phase regions $\domain_{h,\pm}^0$,
with associated submeshes $\mesh_{h,\pm}^0$.
The initial meshes $\mesh_h^0$ are assumed to form
a uniformly shape-regular family.
For $n=0,\ldots,N$, let
$\ale_h^n:\domain_h^0\to\mathbb R^d$
be continuous, piecewise affine ALE maps on $\mesh_h^0$,
with $\ale_h^0=\idmap$, and define
\[
\begin{aligned}
	\domain_h^n
	&:=\ale_h^n(\domain_h^0),
	\qquad
	\domain_{h,\pm}^n
	:=\ale_h^n(\domain_{h,\pm}^0),
	\qquad
	\interface_h^n
	:=\ale_h^n(\interface_h^0),\\
	\mesh_h^n
	&:=\{\ale_h^n(K^0):K^0\in\mesh_h^0\},
	\qquad
	\mesh_{h,\pm}^n
	:=\{\ale_h^n(K^0):K^0\in\mesh_{h,\pm}^0\},
\end{aligned}
\]
where $\domain_h^n$, $\domain_{h,\pm}^n$ and
$\interface_h^n$ approximate $\domain(t_n)$,
$\domain_\pm(t_n)$ and $\interface(t_n)$, respectively,
and satisfy
\[
\overline{\domain_h^n}
=\bigcup_{K\in\mesh_h^n}\overline K,
\qquad
\overline{\domain_{h,\pm}^n}
=\bigcup_{K\in\mesh_{h,\pm}^n}\overline K,
\qquad
\interface_h^n
=\overline{\domain_{h,-}^n}
\cap\overline{\domain_{h,+}^n}.
\]
Let $\interface_{1,h}^0$ and $\interface_{2,h}^0$
be approximations of $\interface_1$ and $\interface_2$
formed by boundary facets, with
$
\partial\domain_h^0
=\overline{\interface_{1,h}^0}
\cup\overline{\interface_{2,h}^0}.
$
The corresponding boundary portions at time $t_n$ are
$
\interface_{i,h}^n
:=\ale_h^n(\interface_{i,h}^0), i=1,2.
$
For each element $K\in\mesh_h^n$ and each facet $F$
of $\mesh_h^n$, define
$
h_K:=\operatorname{diam}(K),
h_F:=\operatorname{diam}(F),$
and $
h:=\max_{K\in\mesh_h^n}h_K.
$
For $t\in[t_n,t_{n+1}]$, $n=0,\ldots,N-1$,
the piecewise linear ALE interpolant and the associated
deformation gradient and Jacobian determinant are defined by
\begin{equation}\label{eq:fd-ale-geometry}
\begin{aligned}
\ale_{h,\tau}
:=\frac{t_{n+1}-t}{\tau}\ale_h^n
+\frac{t-t_n}{\tau}\ale_h^{n+1},
\quad
\defgrad_{h,\tau}:=\refgrad\ale_{h,\tau},
\quad
\jac_{\ale,h,\tau}:=\det\defgrad_{h,\tau}.
\end{aligned}
\end{equation}
At the time nodes, we write
$\defgrad_h^n:=\refgrad\ale_h^n$ and
$\jac_{\ale,h}^n:=\det\defgrad_h^n$.
The discrete domains and interface at time $t$ are defined by
$
\domain_h(t):=\ale_{h,\tau}(\domain_h^0,t)$,
$\domain_{h,\pm}(t):=\ale_{h,\tau}(\domain_{h,\pm}^0,t)$, and
$\interface_h(t):=\ale_{h,\tau}(\interface_h^0,t).
$
The ALE maps preserve the fixed boundary portions:
\[
\ale_{h,\tau}(\interface_{i,h}^0,t)
=\interface_{i,h}^0,
\qquad i=1,2,\quad t\in[0,T].
\]
We assume that
$\ale_{h,\tau}(\cdot,t):\domain_h^0\to\domain_h(t)$
is an orientation-preserving homeomorphism and that
the ALE maps and the mesh velocities defined below satisfy
\begin{subequations}\label{eq:fd-geometry-regularity}
\begin{alignat}{2}
	&\norm{\defgrad_{h,\tau}}_{L^\infty(\domain_h^0)}
	+\norm{\defgrad_{h,\tau}^{-1}}_{L^\infty(\domain_h^0)}
	\le C,
	\qquad t\in[0,T],
	\label{eq:fd-geometry-bounds}\\
	&\max_{1\leq n\leq N}
	\norm{\nabla\meshvel_h^n}_{L^\infty(\domain_h^n)}
	\le C,
	\label{eq:fd-consistency-regularity}
\end{alignat}
\end{subequations}
where $C$ is independent of $h$, $\tau$, and $n$.
The endpoint and interpolated mesh velocities are
\begin{equation}\label{eq:fd-mesh-velocity}
\meshvel_h^{n+1}
:=
\left(
\frac{\ale_h^{n+1}-\ale_h^n}{\tau}
\right)\circ(\ale_h^{n+1})^{-1},
\qquad
\meshvel_{h,\tau}
:=
(\meshvel_h^{n+1}\circ\ale_h^{n+1})
\circ\ale_{h,\tau}^{-1}.
\end{equation}
For $0\leq m,n\leq N$, define
\begin{equation}\label{eq:fd-intertime-map}
	\ale_h^{m,n}
	:=\ale_h^n\circ(\ale_h^m)^{-1}
	:\domain_h^m\to\domain_h^n,
	\quad
	\defgrad_h^{m,n}:=\nabla\ale_h^{m,n},
	\quad
	\jac_{\ale,h}^{m,n}:=\det\defgrad_h^{m,n}.
\end{equation}
For $\vect v_h\in\bm H(\Div;\domain_h^m)$,
define the Piola transfer from $\domain_h^m$ to
$\domain_h^n$ by
\begin{equation}\label{eq:fd-piola-transfer}
\vect v_h^{m,n}
:=
\left[
\bigl(\jac_{\ale,h}^{m,n}\bigr)^{-1}
\defgrad_h^{m,n}\vect v_h
\right]\circ\ale_h^{n,m}.
\end{equation}
The transferred field belongs to
$\bm H(\Div;\domain_h^n)$ and satisfies
$
\nabla\cdot\vect v_h^{m,n}
=
\left[
\bigl(\jac_{\ale,h}^{m,n}\bigr)^{-1}
\nabla\cdot\vect v_h
\right]\circ\ale_h^{n,m},
$
so the divergence-free constraint is preserved.
For \(\vartheta\in\{\density,\visc,\cond\}\), we define the discrete material coefficient \(\vartheta_h^n\) by
$\vartheta_h^n:=\vartheta_-\chi_{\domain_{h,-}^n}+\vartheta_+\chi_{\domain_{h,+}^n}\ \text{in }\domain_h^n.$

\subsection{Consistency of the time discretization}\label{subsec:fd-time-consistency}
To handle the geometric terms induced by Piola transport,
the inertial terms are reformulated before backward Euler
discretization, yielding a linear treatment of the time
and geometric terms compatible with the kinetic-energy balance.
For a time-dependent reference field $\widehat{\vect Z}_h$, define
\begin{equation}\label{eq:fd-time-piola}
\begin{aligned}
    \vect Z_{h,\tau}(t)
    &:=\piola[h,\tau](\widehat{\vect Z}_h(t))
       \circ\ale_{h,\tau}^{-1},
    &\piola[h,\tau](\widehat{\vect Z}_h)
    &:=\jac_{\ale,h,\tau}^{-1}\defgrad_{h,\tau}\widehat{\vect Z}_h,\\
    \dtpiola\vect Z_{h,\tau}
    &:=\piola[h,\tau](\partial_t\widehat{\vect Z}_h)
       \circ\ale_{h,\tau}^{-1}.
\end{aligned}
\end{equation}
The Piola transform is bounded on $\bm L^2$ under
\eqref{eq:fd-geometry-bounds}; the derivative is defined whenever
$\widehat{\vect Z}_h\in H^1(0,T;\bm L^2(\domain_h^0))$.
Set
$
\density_{h,\tau}(t)
:=\density_-\chi_{\domain_{h,-}(t)}
  +\density_+\chi_{\domain_{h,+}(t)}
$
and
$
\widehat{\density}_h
:=\density_{h,\tau}\circ\ale_{h,\tau}=\density_h^0.
$
Thus, $\widehat{\density}_h$ is independent of time and
$\density_{h,\tau}(t_n)=\density_h^n$.

\begin{lem}[{[\citen{LanSun2021}]}]
	\label{lem:fd-geometry-increments}
	Under the bound \eqref{eq:fd-geometry-regularity}, the following
	estimates hold:
	\begin{subequations}\label{eq:fd-time-geometry-increments}
		\begin{align}
			&\norm{\defgrad_h^{n-1,n}-\Id}
			_{L^\infty(\domain_h^{n-1})}
			+\norm{\jac_{\ale,h}^{n-1,n}-1}
			_{L^\infty(\domain_h^{n-1})}
			\le C\tau,
			\label{eq:fd-relative-increments}\\
			&\norm{\defgrad_h^n-\defgrad_h^{n-1}}
			_{L^\infty(\domain_h^0)}
			+\norm{\jac_{\ale,h}^n-\jac_{\ale,h}^{n-1}}
			_{L^\infty(\domain_h^0)}
			\le C\tau,
			\label{eq:fd-reference-increments}
		\end{align}
	\end{subequations}
for $n=1,\ldots,N$, where $C$ is independent of
$h$, $\tau$, and $n$.
\end{lem}

Since Piola transfer does not generally preserve $L^2$ inner products, we combine the inertial and geometric
terms using Piola transport, and establish the consistency of the time approximations while accounting for the induced geometric weights. Differentiating the reference-domain
mass pairing, as in \eqref{eq:cts-transport-fixed-test}, gives,
for a Piola-transported test field $\vect V_{h,\tau}$ satisfying
$\dtpiola\vect V_{h,\tau}=\vect0$,
\begin{equation}\label{eq:fd-time-reformulation}
\begin{aligned}
    &\inner*{\density_{h,\tau}\bigl[
        \dtpiola\vect Z_{h,\tau}
        +(\nabla\meshvel_{h,\tau})\vect Z_{h,\tau}
        -\tfrac12(\nabla\cdot\meshvel_{h,\tau})\vect Z_{h,\tau}
        \bigr]}{\vect V_{h,\tau}}_{\domain_h(t)}\\
    &\qquad=\frac12
       \inner{\density_{h,\tau}\dtpiola\vect Z_{h,\tau}}
       {\vect V_{h,\tau}}_{\domain_h(t)}
       +\frac12\frac{\mathrm d}{\mathrm dt}
       \inner{\density_{h,\tau}\vect Z_{h,\tau}}
       {\vect V_{h,\tau}}_{\domain_h(t)}\\
    &\qquad+\frac12
       \inner*{\density_{h,\tau}
       \bigl[\nabla\meshvel_{h,\tau}
       -(\nabla\meshvel_{h,\tau})^\top\bigr]\vect Z_{h,\tau}}
       {\vect V_{h,\tau}}_{\domain_h(t)}.
\end{aligned}
\end{equation}

\begin{thm}[Consistency of the time terms]\label{thm:fd-time-approximations}
    Fix an initial mesh $\mesh_h^0$. Under
    \eqref{eq:fd-geometry-regularity},
    let $\widehat{\vect U}_h\in
    C^1([0,T];\bm L^2(\domain_h^0))$ be independent of $\tau$, and define
    \[
    \vect U_{h,\tau}(t)
    :=\piola[h,\tau](\widehat{\vect U}_h(t))
    \circ\ale_{h,\tau}^{-1},
    \qquad
    \vect U_h^j:=\vect U_{h,\tau}(t_j),\quad j=0,\ldots,N.
    \]
    For $n=1,\ldots,N$ and any
    $\vect v_h^n\in\bm H(\Div;\domain_h^n)$ with reference
    Piola representative $\widehat{\vect v}_h^{\,n}$, set
    $\vect v_{h,\tau}(t):=
    \piola[h,\tau](\widehat{\vect v}_h^{\,n})\circ\ale_{h,\tau}^{-1}$
    on $[t_{n-1},t_n]$. Then
    \[
    \dtpiola\vect v_{h,\tau}=\vect0,
    \qquad \vect v_{h,\tau}(t_n)=\vect v_h^n,
    \qquad \vect v_{h,\tau}(t_{n-1})=\vect v_h^{n,n-1},
    \]
    and
    \begin{subequations}\label{eq:fd-time-approximations}
    \setlength{\abovedisplayskip}{4pt plus 1pt minus 1pt}
    \setlength{\belowdisplayskip}{4pt plus 1pt minus 1pt}
    \begin{equation}\label{eq:fd-time-previous}
        \inner{\density_h^n\dtpiola\vect U_{h,\tau}(t_n)}
        {\vect v_h^n}_{\domain_h^n}
        =\inner*{\density_h^{n-1}
        \frac{\vect U_h^{n,n-1}-\vect U_h^{n-1}}{\tau}}
        {\vect v_h^{n,n-1}}_{\domain_h^{n-1}}
        +R_{1,h,n}^*(\vect v_h^n),
    \end{equation}
    \begin{equation}\label{eq:fd-time-conservative}
    \begin{aligned}
        &\left.\frac{\mathrm d}{\mathrm dt}
        \inner{\density_{h,\tau}\vect U_{h,\tau}}
        {\vect v_{h,\tau}}_{\domain_h(t)}\right|_{t=t_n}\\
        &\qquad=\frac{
        \inner{\density_h^n\vect U_h^n}{\vect v_h^n}_{\domain_h^n}
        -\inner{\density_h^{n-1}\vect U_h^{n-1}}
        {\vect v_h^{n,n-1}}_{\domain_h^{n-1}}}{\tau}
        +R_{2,h,n}(\vect v_h^n).
    \end{aligned}
    \end{equation}
    \end{subequations}
    Here $\vect U_h^{n,n-1}$ denotes the $\bm L^2$ extension
    of the Piola transfer \eqref{eq:fd-piola-transfer} applied
    to $\vect U_h^n$. The remainders satisfy
    \[
    |R_{1,h,n}^*(\vect v_h^n)|+|R_{2,h,n}(\vect v_h^n)|
    \leq\varepsilon_h(\tau)\norm{\vect v_h^n}_{L^2(\domain_h^n)},
    \qquad \lim_{\tau\to0}\varepsilon_h(\tau)=0,
    \]
    where $\varepsilon_h$ is independent of $n$ and $\vect v_h^n$.
    Time derivatives at $t_n$ are taken from within $[t_{n-1},t_n]$.
\end{thm}

\begin{proof}
	Write $\widehat{\vect U}_h^{\,j}:=\widehat{\vect U}_h(t_j)$ and set
	$\matr G_h:=\jac_{\ale,h,\tau}^{-1}\defgrad_{h,\tau}^{\top}\defgrad_{h,\tau}$.
	On each interval $[t_{n-1},t_n]$, \eqref{eq:fd-ale-geometry} and
	Lemma~\ref{lem:fd-geometry-increments} give
	$\partial_t\defgrad_{h,\tau}=\tau^{-1}(\defgrad_h^n-\defgrad_h^{n-1})$
	and $\partial_t^2\defgrad_{h,\tau}=0$.
	Thus, \eqref{eq:fd-geometry-bounds} and the inverse Piola mapping yield
	\[
	\sum_{j=0}^{2}\norm{\partial_t^j\matr G_h(t)}_{L^\infty(\domain_h^0)}\leq C,
	\qquad
	\norm{\widehat{\vect v}_h^{\,n}}_{L^2(\domain_h^0)}
	\leq C\norm{\vect v_h^n}_{L^2(\domain_h^n)}.
	\]
	Below, $C$ may also depend on
	$\norm{\widehat{\vect U}_h}_{C^1([0,T];\bm L^2(\domain_h^0))}$,
	but is independent of $n$, $\tau$, and $\vect v_h^n$.
	Let $\omega_h$ be the modulus of continuity of
	$\partial_t\widehat{\vect U}_h$ in $\bm L^2(\domain_h^0)$, so that
	$\omega_h(\delta)\to0$ as $\delta\to0$.
	For $\delta_\tau\widehat{\vect U}_h^{\,n}
	:=(\widehat{\vect U}_h^{\,n}-\widehat{\vect U}_h^{\,n-1})/\tau$,
	the fundamental theorem of calculus gives
	\[
	\norm{\partial_t\widehat{\vect U}_h(t_n)
	-\delta_\tau\widehat{\vect U}_h^{\,n}}_{L^2(\domain_h^0)}
	\leq\omega_h(\tau),
	\qquad
	\norm{\delta_\tau\widehat{\vect U}_h^{\,n}}_{L^2(\domain_h^0)}\leq C.
	\]
	Changing variables to $\domain_h^0$ in \eqref{eq:fd-time-previous}
	gives the remainder
	\[
	\begin{aligned}
	R_{1,h,n}^*(\vect v_h^n)
	={}&\int_{\domain_h^0}\widehat{\density}_h\,
	\matr G_h(t_n)\bigl[\partial_t\widehat{\vect U}_h(t_n)
	-\delta_\tau\widehat{\vect U}_h^{\,n}\bigr]
	\cdot\widehat{\vect v}_h^{\,n}\,\dd\widehat{\vect x}\\
	&+\int_{\domain_h^0}\widehat{\density}_h\,
	\bigl[\matr G_h(t_n)-\matr G_h(t_{n-1})\bigr]
	\delta_\tau\widehat{\vect U}_h^{\,n}
	\cdot\widehat{\vect v}_h^{\,n}\,\dd\widehat{\vect x}.
	\end{aligned}
	\]
	The preceding bounds and the Cauchy--Schwarz inequality imply
	\[
	|R_{1,h,n}^*(\vect v_h^n)|
	\leq C[\omega_h(\tau)+\tau]\norm{\vect v_h^n}_{L^2(\domain_h^n)}.
	\]
	For \eqref{eq:fd-time-conservative}, set
	\[
	M(t):=\inner{\density_{h,\tau}\vect U_{h,\tau}}
	{\vect v_{h,\tau}}_{\domain_h(t)}
	=\int_{\domain_h^0}\widehat{\density}_h\,
	\bigl[\matr G_h(t)\widehat{\vect U}_h(t)\bigr]
	\cdot\widehat{\vect v}_h^{\,n}\,\dd\widehat{\vect x}.
	\]
	Since $\widehat{\density}_h$ and $\widehat{\vect v}_h^{\,n}$
	are independent of time, differentiation and the preceding estimates give,
	for $s,t\in[t_{n-1},t_n]$,
	\[
	|M'(t)-M'(s)|
	\leq C[\omega_h(|t-s|)+|t-s|]\norm{\vect v_h^n}_{L^2(\domain_h^n)}.
	\]
	The endpoint values of $M$ give \eqref{eq:fd-time-conservative} with
	\[
	\begin{aligned}
	R_{2,h,n}(\vect v_h^n)
	&=M'(t_n)-\frac{M(t_n)-M(t_{n-1})}{\tau}
	=\frac1\tau\int_{t_{n-1}}^{t_n}[M'(t_n)-M'(s)]\,\dd s,\\
	|R_{2,h,n}(\vect v_h^n)|
	&\leq C[\omega_h(\tau)+\tau]\norm{\vect v_h^n}_{L^2(\domain_h^n)}.
	\end{aligned}
	\]
	Taking $\varepsilon_h(\tau)=C[\omega_h(\tau)+\tau]$
	completes the proof.
\end{proof}

\subsection{Structure-preserving fully discrete scheme}\label{subsec:fd-spatial-scheme}
Building on the time approximations above, we now introduce the spatial discretizations of the bulk equations and the moving interface to arrive at the fully discrete scheme.
Let $\faces_{h,\mathrm{int}}^n$,
$\faces_{h,\partial}^n$, and $\faces_{h,\Gamma}^n$
denote the sets of interior, boundary, and interface
facets, respectively, and $\faces_{h}^n:=\faces_{h,\mathrm{int}}^n\cup\faces_{h,\partial}^n$. They are induced by the ALE maps:
\[
\faces_{h,\bullet}^n
=
\{\ale_h^n(F^0):F^0\in\faces_{h,\bullet}^0\},
\qquad
\bullet\in\{\mathrm{int},\partial,\Gamma\}.
\]

For each interior facet $F\in\faces_{h,\mathrm{int}}^n$ shared by $K_-$ and $K_+$,
let $\normal_h^n$ be the unit normal directed from
$K_-$ to $K_+$, and the outward
unit normal on boundary facets. For $F\in\faces_{h,\Gamma}^n$, choose the local
element labels such that
$
K_-\in\mesh_{h,-}^n,
K_+\in\mesh_{h,+}^n.
$
The jump and average of a piecewise
smooth field $\psi$ on $F$ are defined by
\begin{equation}\label{eq:fd-jumps}
	\jump{\psi}:=\psi_--\psi_+,
	\qquad
	\avg{\psi}:=\frac12(\psi_++\psi_-),
\end{equation}
where $\psi_\pm$ denote the traces of $\psi$ from
$K_\pm$.
On boundary facets $F\in\faces_{h,\partial}^n$, set $\avg{\psi}=\jump{\psi}=\psi|_F$.
The bulk and interface inner products are
\[
\inner{f}{g}_{\domain_h^n}
:=
\sum_{i\in\{-,+\}}
\sum_{K\in\mesh_{h,i}^n}
\int_K fg\,\dd x,
\qquad
\dual{f}{g}_{\interface_h^n}
:=
\sum_{F\in\faces_{h,\Gamma}^n}
\int_F fg\,\dd s.
\]
For each $F\in\faces_{h,\Gamma}^n$, denote the vertices
of $F$ by $\vect q_{F,j}^n$, $j=1,\ldots,d$.
For piecewise continuous functions $f$ and $g$,
define the mass-lumped interface inner product by
\begin{equation}\label{eq:fd-surface-lumping}
	\dual{f}{g}_{\interface_h^n}^{h}
	:=
	\sum_{F\in\faces_{h,\Gamma}^n}
	\frac{|F|}{d}
	\sum_{j=1}^{d}
	\bigl((f|_F)(g|_F)\bigr)(\vect q_{F,j}^n),
\end{equation}
where $|F|$ denotes the $(d-1)$-dimensional measure
of $F$, and vertex values are defined as limits taken from within the corresponding facet.
On $[t_n,t_{n+1}]$, $n=0,\ldots,N-1$, interpolate
each vertex linearly to the corresponding vertex
$\vect q_{F,j}^{n+1}$:
\begin{equation}\label{eq:fd-interface-interpolation}
	\vect q_{F,j}(t)
	:=
	\frac{t_{n+1}-t}{\tau}\vect q_{F,j}^n
	+\frac{t-t_n}{\tau}\vect q_{F,j}^{n+1}.
\end{equation}
Let $F(t)$ be the facet with vertices
$\vect q_{F,j}(t)$, $j=1,\ldots,d$, and
$\normal_h(t)$ denote the unit normal to
$\interface_h(t)$ directed from the negative
to the positive phase.
Following \cite{GarckeNuernbergZhao2023}, define
the time-weighted normal on $\interface_h^n$ by
\begin{equation}\label{eq:fd-weighted-normal}
	\normal_h^{n+\frac12}\big|_F
	:=
	\frac{1}{\tau|F|}
	\int_{t_n}^{t_{n+1}}
	|F(t)|\,
	\normal_h(t)\big|_{F(t)}\,\dd t,
	\qquad F\in\faces_{h,\Gamma}^n.
\end{equation}

For an integer $m\geq0$, let $\mathbb P_m(D)$
denote the space of scalar polynomials of total
degree at most $m$ on $D$.
For a fixed integer $k\geq1$ and $n=0,\ldots,N$,
define the finite element spaces on $\domain_h^n$
and $\interface_h^n$ by
\begin{equation*}\label{eq:fd-spaces}
	\begin{aligned}
		&\Sspace_h^n
		:=
		\bigl\{
		\zeta_h^n\in H^1(\interface_h^n):
		\zeta_h^n\circ
		(\ale_h^n|_{\interface_h^0})
		=\zeta_h^0,\
		\zeta_h^0|_{F^0}\in\mathbb P_1(F^0), \ F^0\in\faces_{h,\Gamma}^0
		\bigr\},\\
		&\Wspace_h^n
		:=
		\bigl\{
		\vect\eta_h^n\in \bm H^1(\interface_h^n):
		\vect\eta_h^n\circ
		(\ale_h^n|_{\interface_h^0})
		=\vect\eta_h^0,\
		\vect\eta_h^0|_{F^0}\in[\mathbb P_1(F^0)]^d,\ F^0\in\faces_{h,\Gamma}^0
		\bigr\},\\
		&\Vspace_h^n
		:=
		\biggl\{
		\vect v_h^n\in\bm H(\Div;\domain_h^n):
		\vect v_h^n\circ\ale_h^n
		=
		\frac{\defgrad_h^n}{\jac_{\ale,h}^n}
		\vect v_h^0,\
		\vect v_h^0|_{K^0}
		\in[\mathbb P_k(K^0)]^d,\ K^0\in\mesh_h^0
		\biggr\},\\
		&\Vspace_{h,0}^n
		:=
		\bigl\{
		\vect v_h^n\in\Vspace_h^n:
		\vect v_h^n\cdot\normal_h^n=0
		\text{ on }
		\interface_{1,h}^n\cup\interface_{2,h}^n
		\bigr\},\\
		&\Qspace_h^n
		:=
		\bigl\{
		q_h^n\in L^2_0(\domain_h^n):
		q_h^n\circ\ale_h^n=q_h^0,\
		q_h^0|_{K^0}\in\mathbb P_{k-1}(K^0), \ K^0 \in \mathcal{T}_h^0
		\bigr\},\\
		&\Xspace_{h}^n
		:=\Vspace_{h}^n,\quad
		\Xspace_{h,0}^n
		:=\Vspace_{h,0}^n,\quad
		\Yspace_h^n
		:=\Qspace_h^n,
	\end{aligned}
\end{equation*}
where $L_0^2(\domain_h^n):=\{q\in L^2(\domain_h^n):\int_{\domain_h^n} q\,\mathrm dx=0\}$.
The spaces $\Vspace_h^n$ and $\Xspace_h^n$ are
$\mathrm{BDM}_k$ spaces. Let
$$
\bm H^1(\mesh_h^n)
:=
\left\{
\vect v_h^n\in\bm L^2(\domain_h^n):
\vect v_h^n|_K\in\bm H^1(K)
\ \forall K\in\mesh_h^n
\right\},
$$
and define the discrete $H^1$-type norm based on the
symmetric gradient on $\bm H^1(\mesh_h^n)$:
\begin{equation*}\label{eq:fd-discrete-norms}
	\begin{aligned}
		\norm{\vect v_h}_{1,h}^2
		:=
		\sum_{K\in\mesh_h^n}
		\norm{\strain_h(\vect v_h)}_{L^2(K)}^2
		+
		\sum_{F\in\faces_{h,D}^n}
		h_F^{-1}
		\norm{\jump{\vect v_h}}_{L^2(F)}^2,
	\end{aligned}
\end{equation*}
where
$\faces_{h,D}^n
:=
\faces_{h,\mathrm{int}}^n
\cup
\{
F\in\faces_{h,\partial}^n:
F\subset\overline{\interface_{1,h}^n}
\},$
and
$
\strain_h(\vect v_h)
:=
\frac12
\bigl(
\nabla_h\vect v_h+
(\nabla_h\vect v_h)^\top
\bigr),
$
with $\nabla_h$ denoting the elementwise gradient.

To extend the interface update to the bulk mesh,
define
\[
\bm{ M}_h^n
:=
\left\{
\vect\xi_h\in\bm H^1(\domain_h^n):
\vect\xi_h|_K\in[\mathbb P_1(K)]^d
\ \forall K\in\mesh_h^n,\quad
\vect\xi_h\cdot\normal_h^n=0
\text{ on }\partial\domain_h^n
\right\}.
\]
For $n=1,\ldots,N$,
given the interface map
$\ale_h^{n-1,n}|_{\interface_h^{n-1}}$,
find $\vect\psi_h^{n}\in\bm{M}_h^{n-1}$
with
$
\vect\psi_h^{n}|_{\interface_h^{n-1}}
=
\ale_h^{n-1,n}|_{\interface_h^{n-1}}-\idmap,
$
such that
\begin{equation}\label{eq:fd-mesh-elasticity}
	\begin{aligned}
		&2\inner{
			\lambda_h^{n-1}\strain(\vect\psi_h^{n})
		}{
			\strain(\vect\xi_h)
		}_{\domain_h^{n-1}}
		+
		\inner{
			\lambda_h^{n-1}\nabla\cdot\vect\psi_h^{n}
		}{
			\nabla\cdot\vect\xi_h
		}_{\domain_h^{n-1}}
		=0
	\end{aligned}
\end{equation}
for all $\vect\xi_h\in\bm{M}_h^{n-1}$
satisfying
$\vect\xi_h|_{\interface_h^{n-1}}=\vect0$.
Following \cite{GarckeNuernbergZhao2023},
the elementwise weight is chosen as
\[
\lambda_h^{n-1}|_K
:=
1+
\frac{
	\max_{K'\in\mesh_h^{n-1}}|K'|
	-
	\min_{K'\in\mesh_h^{n-1}}|K'|
}{|K|},
\qquad K\in\mesh_h^{n-1}.
\]
The bulk ALE map and the mesh velocity are
then obtained from
\begin{equation*}\label{eq:fd-mesh-update}
	\begin{aligned}
		&\ale_h^{n-1,n}
		:=\idmap+\vect\psi_h^{n},
		\quad
		\ale_h^{n}
		:=\ale_h^{n-1,n}\circ\ale_h^{n-1},
		\\
		&\meshvel_h^{n}
		:=
		\frac{\vect\psi_h^{n}}{\tau}
		\circ(\ale_h^{n-1,n})^{-1}
		=
		\left(
		\frac{\ale_h^{n}-\ale_h^{n-1}}{\tau}
		\right)\circ(\ale_h^{n})^{-1}.
	\end{aligned}
\end{equation*}
For each fixed time level $n$, we discretize the viscous term by the SIPDG method: 
\begin{gather}
	\hspace{2.8em}\begin{aligned}
		&
		\viscform_h(\visc_h^n; \vect z_h,\vect v_h)
		:=
		\sum_{K\in\mesh_h^n}
		\inner{2\visc_h^n\strain_h(\vect z_h)}
		{\strain_h(\vect v_h)}_K
		+\alpha
		\sum_{F\in\faces_{h,D}^n}
		\frac{\avg{\visc_h^n}}{h_F}
		\dual{\jump{\vect z_h}}
		{\jump{\vect v_h}}_F\\
		&
		-\sum_{F\in\faces_{h,D}^n}
		2
		\left(
		\dual{\avg{\visc_h^n\strain_h(\vect z_h)}\normal_h^n}
		{\jump{\vect v_h}}_F
		+
		\dual{\avg{\visc_h^n\strain_h(\vect v_h)}\normal_h^n}
		{\jump{\vect z_h}}_F
		\right),
	\end{aligned}
\label{eq:fd-viscous-form}
\end{gather}
where \(\alpha>0\) is the interior penalty parameter, a mesh-independent constant chosen sufficiently large to guarantee the coercivity of $\viscform_h$.
And the convective term is discretized by the density-weighted Temam form:
\begin{equation}\label{eq:fd-convection-form}
	\begin{aligned}
		&\convform_h(\density_h^n;
		\vect\beta_h,\vect z_h,\vect v_h)
		\\
		&:=
		\sum_{K\in\mesh_h^n}
		\inner{
			\density_h^n
			(\vect\beta_h\cdot\nabla)\vect z_h
		}{\vect v_h}_K
		-\frac12
		\sum_{F\in\faces_{h}^n}
		\dual{
			\jump{\density_h^n\vect\beta_h}
			\cdot\normal_h^n
		}{\avg{\vect z_h\cdot\vect v_h}}_F \\
		&+
		\frac12
		\sum_{K\in\mesh_h^n}
		\inner{
			\density_h^n
			(\nabla\cdot\vect\beta_h)\vect z_h
		}{\vect v_h}_K
		-\sum_{F\in\faces_{h}^n}
		\dual{
			\bigl(
			\avg{\density_h^n\vect\beta_h}
			\cdot\normal_h^n
			\bigr)
			\jump{\vect z_h}
		}{\avg{\vect v_h}}_F,
	\end{aligned}
\end{equation}

We next establish the coercivity of the viscous bilinear
form $a_h$ and the skew-symmetry of the convective form
$c_h$ in the last two arguments.
The preceding geometric bounds imply
\begin{equation}\label{eq:fd-uniform-ale-bounds}
	\sup_{h,n}\max_{K^0\in\mesh_h^0}
	\left(
	\norm{\defgrad_h^n}_{L^\infty(K^0)}
	+
	\norm{(\defgrad_h^n)^{-1}}_{L^\infty(K^0)}
	\right)
	\leq C_A,
\end{equation}
where $C_A$ is independent of $h$, $\tau$, and $n$.
\begin{lem}
	\label{lem:fd-discrete-forms}
	Under the uniform bounds in \eqref{eq:fd-uniform-ale-bounds}, there exists
	$\alpha_0>0$, independent of $h$, $\tau$, and $n$,
	such that, for $\alpha\geq\alpha_0$,
	\begin{equation}\label{eq:fd-viscous-coercivity}
		\viscform_h(\visc_h^n;\vect v_h,\vect v_h)
		\geq
		\visc_{\min}\norm{\vect v_h}_{1,h}^2,
		\qquad
		\forall\vect v_h\in\Vspace_{h,0}^n,
	\end{equation}
	where $\visc_{\min}:=\min\{\visc_-,\visc_+\}$.
	Moreover, for any
	$\vect\beta_h\in\bm H^1(\mesh_h^n)$ satisfying
	$\vect\beta_h\cdot\normal_h^n=0$ on
	$\partial\domain_h^n$, the convective form satisfies
	\begin{equation}\label{eq:fd-convective-skew}
		\convform_h(
		\density_h^n;\vect\beta_h,\vect z_h,\vect v_h)
		=
		-\convform_h(
		\density_h^n;\vect\beta_h,\vect v_h,\vect z_h),
		\qquad
		\forall\vect z_h,\vect v_h\in\Vspace_{h,0}^n.
	\end{equation}
	In particular,
	\[
	\convform_h(
	\density_h^n;\vect\beta_h,\vect v_h,\vect v_h)=0.
	\]
\end{lem}

The proof of coercivity is similar to that of
\cite[Lemma~4.4]{CharrierMaySchnepp2017} and is omitted.
The skew-symmetry follows from elementwise integration
by parts and the zero normal boundary trace of
$\vect\beta_h$.

\Needspace{10\baselineskip}
The time terms below follow \eqref{eq:fd-time-reformulation}
and the approximations in Theorem~\ref{thm:fd-time-approximations}.
The fully discrete scheme reads as follows.
Given
$\ale_h^{-1}:=\ale_h^0,
\mesh_h^{-1}:=\mesh_h^0,
\domain_h^{-1}:=\domain_h^0,
\interface_h^{-1}:=\interface_h^0,
\density_h^{-1}:=\density_h^0,
\meshvel_h^0:=\vect{0}$ and an initial velocity
$\vel_h^0\in\Vspace_{h,0}^0$ satisfying
$\nabla\cdot\vel_h^0=0$,
for $n=0,\ldots,N-1$, find
$(\vel_h^{n+1},\pres_h^{n+1},
\curr_h^{n+1},\pot_h^{n+1},
\ale_h^{n,n+1}\big|_{\interface_h^{n}},
\curv_h^{n+1})
\in
\Vspace_{h,0}^{n}\times\Qspace_h^{n}
\times\Xspace_{h,0}^{n}\times\Yspace_h^{n}
\times\Wspace_h^{n}\times\Sspace_h^{n},$
such that
\begin{subequations}\label{eq:fd-scheme}
	\makeatletter
	\@fleqntrue
	\@mathmargin=3.8em\relax
	\makeatother
	\setlength{\jot}{1.5pt}
	\begin{gather}
		\begin{aligned}[c]
		&\frac{1}{2\tau}
		\inner{\density_h^{n}\vel_h^{n+1}}
		{\vect{v}_h}_{\domain_h^{n}}
		-\frac{1}{\tau}
		\inner{\density_h^{n-1}\vel_h^{n}}
		{\vect{v}_h^{n,n-1}}_{\domain_h^{n-1}}
		\\
		&\hspace{0.4em}+\frac{1}{2\tau}
		\inner{
			\density_h^{n-1}(\vel_h^{n+1})^{n,n-1}
		}{\vect{v}_h^{n,n-1}}_{\domain_h^{n-1}}
		+\frac12\inner*{
			\density_h^{n}
			\bigl[
			\nabla\meshvel_h^{n}
			-(\nabla\meshvel_h^{n})^\top
			\bigr]\vel_h^{n+1}
		}{\vect{v}_h}_{\domain_h^n}
		\\
		&\hspace{0.4em}+\convform_h(
		\density_h^n;(\vel_h^{n})^{n-1,n}-\meshvel_h^{n},
		\vel_h^{n+1},\vect{v}_h
		)-\inner{\pres_h^{n+1}}
		{\nabla\cdot\vect{v}_h}_{\domain_h^n}
		+\viscform_h(\visc_h^n;\vel_h^{n+1},\vect{v}_h)
		\\
		&\hspace{0.4em}-\inner{\curr_h^{n+1}\times\magfield^{n+1}}
		{\vect{v}_h}_{\domain_h^n}
		-\surften
		\dual{\curv_h^{n+1}\normal_h^n}
		{\vect{v}_h}_{\interface_h^n}
		=
		\inner{\density_h^{n}\force^{n+1}}
		{\vect{v}_h}_{\domain_h^n},
		\end{aligned}
		\label{eq:fd-momentum}\\
		\inner{\nabla\cdot\vel_h^{n+1}}
		{q_h}_{\domain_h^n}=0,
		\label{eq:fd-incompressibility}\\
		\inner{(\cond_h^{n})^{-1}\curr_h^{n+1}}
		{\vect{K}_h}_{\domain_h^n}
		-\inner{\pot_h^{n+1}}
		{\nabla\cdot\vect{K}_h}_{\domain_h^n}
		-\inner{\vel_h^{n+1}\times\magfield^{n+1}}
		{\vect{K}_h}_{\domain_h^n}=0,
		\label{eq:fd-ohm}\\
		\inner{\nabla\cdot\curr_h^{n+1}}
		{\varphi_h}_{\domain_h^n}=0,
		\label{eq:fd-charge}\\
		\dual{\curv_h^{n+1}\normal_h^{n+1/2}}
		{\vect{\eta}_h}_{\interface_h^n}^{h}
		+\dual{
			\nabla_{\interface_h^n}
			\ale_h^{n,n+1}\big|_{\interface_h^{n}}
		}{
			\nabla_{\interface_h^n}\vect{\eta}_h
		}_{\interface_h^n}
		=0,
		\label{eq:fd-curvature}\\*
		\dual*{
			\frac{
				\ale_h^{n,n+1}\big|_{\interface_h^{n}}
				-\idmap
			}{\tau}
			\cdot\normal_h^{n+1/2}
		}{\zeta_h}_{\interface_h^n}^{h}
		=
		\dual{\vel_h^{n+1}\cdot\normal_h^n}
		{\zeta_h}_{\interface_h^n},
		\label{eq:fd-kinematic}
	\end{gather}
\end{subequations}
for all
$
(\vect{v}_h,q_h,\vect{K}_h,\varphi_h,
\vect{\eta}_h,\zeta_h)
\in
\Vspace_{h,0}^n\times\Qspace_h^n
\times\Xspace_{h,0}^n\times\Yspace_h^n
\times\Wspace_{h}^n\times\Sspace_h^n.
$
The updated interface and the discrete interface
velocity are given by
\[
\interface_h^{n+1}
=
\ale_h^{n,n+1}\big|_{\interface_h^n}
(\interface_h^n),
\qquad
\surfvel_h^{n+1}
:=
\tau^{-1}(\ale_h^{n,n+1}\big|_{\interface_h^n}-\idmap)
\in\Wspace_h^n.
\]

In what follows, we first show that both the velocity and the current density are exactly divergence-free, and then establish energy stability and volume conservation.
\begin{prop}[The mass and charge conservation]
	\label{prop:fd-local-conservation}
	For $n=0,\ldots,N-1$, the discrete velocity
	$\vel_h^{n+1}$ and current density $\curr_h^{n+1}$
	obtained from the fully discrete scheme
	\eqref{eq:fd-scheme} satisfy
	\begin{equation}\label{eq:fd-exact-divergence}
		\nabla\cdot\vel_h^{n+1}=0,
		\qquad
		\nabla\cdot\curr_h^{n+1}=0
		\qquad\text{in }\domain_h^n.
	\end{equation}
\end{prop}
\begin{proof}
	The local polynomial structure, affine Piola mappings, and homogeneous normal
	boundary conditions imply
	\[
	\nabla\cdot\Vspace_{h,0}^n\subset\Qspace_h^n,
	\qquad
	\nabla\cdot\Xspace_{h,0}^n\subset\Yspace_h^n.
	\]
	Testing \eqref{eq:fd-incompressibility} and \eqref{eq:fd-charge} with
	$\nabla\cdot\vel_h^{n+1}$ and $\nabla\cdot\curr_h^{n+1}$, respectively, gives
	\[
	\norm{\nabla\cdot\vel_h^{n+1}}_{L^2(\domain_h^n)}^2
	+\norm{\nabla\cdot\curr_h^{n+1}}_{L^2(\domain_h^n)}^2=0.
	\]
	Thus, \eqref{eq:fd-exact-divergence} holds on each element and globally
	in the distributional sense.
\end{proof}

\Needspace{12\baselineskip}
Define the discrete energy by
$\energy_h^n$$:=\frac12\norm{(\density_h^{n-1})^{1/2}\vel_h^n}_{L^2(\domain_h^{n-1})}^2+\surften|\interface_h^n|, n=0,\ldots,N.$

\begin{thm}
	\label{thm:fd-energy-stability}
	Let
	$(
	\vel_h^{n+1},\pres_h^{n+1},
	\curr_h^{n+1},\allowbreak\pot_h^{n+1},
	\ale_h^{n,n+1}|_{\interface_h^n},
	\curv_h^{n+1}
	)$
	be a solution of \eqref{eq:fd-scheme}.
	Then, for $\ell=0,\ldots,N-1$,
	\begin{equation}\label{eq:fd-energy-estimate}
		\begin{aligned}
			&\energy_h^{\ell+1}
			+\tau\visc_{\min}
			\sum_{n=0}^{\ell}
			\norm{\vel_h^{n+1}}_{1,h}^2
			+\tau
			\sum_{n=0}^{\ell}
			\norm{
				(\cond_h^n)^{-1/2}\curr_h^{n+1}
			}_{L^2(\domain_h^n)}^2
			\\
			&\qquad\leq
			\energy_h^0
			+\tau
			\sum_{n=0}^{\ell}
			\inner{
				\density_h^n\force^{n+1}
			}{\vel_h^{n+1}}_{\domain_h^n}.
		\end{aligned}
	\end{equation}
	In particular, for $\force=\vect0$, $\energy_h^{\ell+1}\leq\energy_h^0$.
	The phase volumes satisfy
	\begin{equation}\label{eq:fd-phase-volume-conservation}
		|\domain_{h,\pm}^{n+1}|
		=
		|\domain_{h,\pm}^n|,
		\qquad n=0,\ldots,N-1.
	\end{equation}
\end{thm}
\begin{proof}
	Testing \eqref{eq:fd-momentum}--\eqref{eq:fd-charge} with
	$(\vect v_h,q_h,\vect K_h,\varphi_h)
	=(\vel_h^{n+1},\pres_h^{n+1},
	\curr_h^{n+1},\pot_h^{n+1})$,
	respectively, summing the four equations, and multiplying
	by $\tau$, we obtain the following inequality using
	Lemma~\ref{lem:fd-discrete-forms},
	the skew-symmetry of
	$\nabla\meshvel_h^n-(\nabla\meshvel_h^n)^\top$,
	and the identity
	$2(\vect a-\vect b)\cdot\vect a
	=|\vect a|^2-|\vect b|^2+|\vect a-\vect b|^2$:
	\begin{equation}\label{eq:fd-bulk-energy-balance}
		\begin{aligned}
			&\frac12
			\norm{
				(\density_h^n)^{1/2}\vel_h^{n+1}
			}_{L^2(\domain_h^n)}^2
			-
			\frac12
			\norm{
				(\density_h^{n-1})^{1/2}\vel_h^n
			}_{L^2(\domain_h^{n-1})}^2
			+\tau\viscform_h(\visc_h^n;
			\vel_h^{n+1},\vel_h^{n+1})\\
			&+\tau
			\norm{
				(\cond_h^n)^{-1/2}\curr_h^{n+1}
			}_{L^2(\domain_h^n)}^2
			-\tau\surften
			\dual{
				\curv_h^{n+1}\normal_h^n
			}{\vel_h^{n+1}}_{\interface_h^n}
			\leq
			\tau
			\inner{
				\density_h^n\force^{n+1}
			}{\vel_h^{n+1}}_{\domain_h^n}.
		\end{aligned}
	\end{equation}
	Next, take
	$
	\vect\eta_h
	=
	\ale_h^{n,n+1}\big|_{\interface_h^n}
	-\idmap,
	\zeta_h=\curv_h^{n+1}
	$
	in \eqref{eq:fd-curvature} and
	\eqref{eq:fd-kinematic}, respectively.
	The matching mass-lumped pairings give
	\begin{equation}\label{eq:fd-capillary-energy}
		\begin{aligned}
			-\tau\surften
			\dual{
				\curv_h^{n+1}\normal_h^n
			}{\vel_h^{n+1}}_{\interface_h^n}
			&=
			\surften
			\dual{
				\nabla_{\interface_h^n}
				\ale_h^{n,n+1}\big|_{\interface_h^n}
			}{
				\nabla_{\interface_h^n}
				\bigl(
				\ale_h^{n,n+1}\big|_{\interface_h^n}
				-\idmap
				\bigr)
			}_{\interface_h^n}.
		\end{aligned}
	\end{equation}
	The surface area inequality
	\cite[Lemma~3.1]{GarckeNuernbergZhao2023}
	implies
	\[
	\dual{
		\nabla_{\interface_h^n}
		\ale_h^{n,n+1}\big|_{\interface_h^n}
	}{
		\nabla_{\interface_h^n}
		\bigl(
		\ale_h^{n,n+1}\big|_{\interface_h^n}
		-\idmap
		\bigr)
	}_{\interface_h^n}
	\geq
	|\interface_h^{n+1}|-|\interface_h^n|.
	\]
	Combining \eqref{eq:fd-bulk-energy-balance}-\eqref{eq:fd-capillary-energy} with \eqref{eq:fd-viscous-coercivity},
	we obtain \eqref{eq:fd-energy-estimate}
	after summing over $n=0,\ldots,\ell$.
	
	Taking $\zeta_h=1\in\Sspace_h^n$ in
	\eqref{eq:fd-kinematic} and using the transport identity
	together with \eqref{eq:fd-weighted-normal}, we obtain
	\[
	\begin{aligned}
		|\domain_{h,-}^{n+1}|-|\domain_{h,-}^n|
		=
		\dual*{
			\bigl(
			\ale_h^{n,n+1}|_{\interface_h^n}-\idmap
			\bigr)\cdot\normal_h^{n+1/2}
		}{1}_{\interface_h^n}^{h}
		=
		\tau\int_{\interface_h^n}
		\vel_h^{n+1}\cdot\normal_h^n\,\dd s.
	\end{aligned}
	\]
	Using Proposition~\ref{prop:fd-local-conservation}
	and the divergence theorem gives
	\[
	\int_{\interface_h^n}
	\vel_h^{n+1}\cdot\normal_h^n\,\dd s
	=
	\int_{\domain_{h,-}^n}
	\nabla\cdot\vel_h^{n+1}\,\dd x
	-
	\int_{\partial\domain_{h,-}^n\cap\partial\domain_h^n}
	\vel_h^{n+1}\cdot\wallnormal\,\dd s
	=0.
	\]
	Since $|\domain_h^{n+1}|=|\domain_h^n|$,
	the positive-phase volume is also conserved,
	proving \eqref{eq:fd-phase-volume-conservation}.
\end{proof}

\subsection{Extension to moving contact lines}
\label{subsec:fd-moving-contact-line}
	Consider an open interface in 3D whose
	boundary lies on fixed planar walls
	$\Sigma_w\subset\interface_2$, see Figure~\ref{fig:interface-conormal}.
	We retain the free-slip condition on $\Sigma_w$.
	Let $\Sigma_{w,-}(t)$ denote the wall region wetted
	by $\domain_-(t)$, with outward unit conormal
	$\conormal_w$ along $\partial\interface(t)$.
	Following \cite{ZhaoRen2020ContactLine},
	the dynamic contact angle $\theta_d$, measured
	through $\domain_-(t)$, satisfies
	\[
	\xi\,\surfvel\cdot\conormal_w
	=\surften(\cos\theta_Y-\cos\theta_d),
	\qquad
	\surfvel\cdot\wallnormal=0
	\quad\text{on }\partial\interface(t),
	\]
	where $\theta_Y\in(0,\pi)$ is the
	equilibrium contact angle and $\xi>0$ is the
	contact-line friction coefficient.
	
	At the discrete level, let
	$\Sigma_{w,-}^n$ and $\conormal_{w,h}^n$
	denote the corresponding wetted wall region
	and outward unit conormal.
	Define
	$
	\Wspace_{h,0}^n
	:=
	\left\{
	\vect\eta_h\in\Wspace_h^n:
	\vect\eta_h\cdot\wallnormal=0
	\text{ on }\partial\interface_h^n
	\right\}.
	$
	The interface displacement satisfies
	$
	\ale_h^{n,n+1}|_{\interface_h^n}-\idmap
	\in\Wspace_{h,0}^n.
	$
	The impermeability condition in $\Vspace_{h,0}^n$
	and the wall-preserving ALE maps give
	$
	\bigl(
	(\vel_h^n)^{n-1,n}-\meshvel_h^n
	\bigr)\cdot\wallnormal=0
	\quad\text{on }\partial\domain_h^n,
	$
	so \eqref{eq:fd-convection-form} retains
	the skew-symmetry established in
	Lemma~\ref{lem:fd-discrete-forms}.
	For each contact-line edge
	$e\subset\partial\interface_h^n$,
	let $e(t)$ follow the piecewise linear ALE motion
	and define
	\[
	\overline{\conormal}_{w,h}^{\,n+1/2}\big|_e
	:=
	\frac{1}{\tau|e|}
	\int_{t_n}^{t_{n+1}}
	|e(t)|\,
	\conormal_{w,h}(t)\big|_{e(t)}
	\,\dd t,
	\]
	where $\conormal_{w,h}(t)$ is the outward unit
	conormal of the evolving discrete wetted wall region.
	For scalar functions $f$ and $g$ on
	$\partial\interface_h^n$, define
	$
	\dual{f}{g}_{\partial\interface_h^n}
	:=
	\sum_{e\subset\partial\interface_h^n}
	\int_e fg\,\dd\ell,
	$
	where $\dd\ell$ denotes the arc-length element.
	For vector-valued functions, $fg$ is replaced by
	$\vect f\cdot\vect g$.
	For $\vect\eta_h\in\Wspace_{h,0}^n$,
	replace \eqref{eq:fd-curvature} by
	\begin{gather}
		\hspace{2.8em}\begin{aligned}
		&
			\surften
			\dual{\curv_h^{n+1}\normal_h^{n+1/2}}
			{\vect\eta_h}_{\interface_h^n}^{h}
			+\surften
			\dual{
				\nabla_{\interface_h^n}
				\bigl(
				\ale_h^{n,n+1}|_{\interface_h^n}
				\bigr)
			}{
				\nabla_{\interface_h^n}\vect\eta_h
			}_{\interface_h^n}\\
			&
			+\xi
			\dual{
				\surfvel_h^{n+1}\cdot\conormal_{w,h}^n
			}{
				\vect\eta_h\cdot\conormal_{w,h}^n
			}_{\partial\interface_h^n}
			=
			\surften\cos\theta_Y
			\dual{
				\overline{\conormal}_{w,h}^{\,n+1/2}
			}{\vect\eta_h}_{\partial\interface_h^n}.
		\end{aligned}
	\label{eq:fd-mcl-curvature}
\end{gather}
	Together with
	\eqref{eq:fd-kinematic}, the identity
	$
	\dual{
		\overline{\conormal}_{w,h}^{\,n+1/2}
	}{
		\ale_h^{n,n+1}|_{\interface_h^n}-\idmap
	}_{\partial\interface_h^n}
	=
	|\Sigma_{w,-}^{n+1}|-|\Sigma_{w,-}^n|
	$
	accounts for the change in the wall energy.
	
	Define
	$
	\mathcal E_h^n
	:=
	\energy_h^n
	-\surften\cos\theta_Y|\Sigma_{w,-}^n|.
	$
	Under the assumptions of
	Theorem~\ref{thm:fd-energy-stability},
	the same testing argument yields
	\begin{equation}\label{eq:fd-mcl-energy}
		\begin{aligned}
			\mathcal E_h^{n+1}
			&+\tau\visc_{\min}
			\norm{\vel_h^{n+1}}_{1,h}^2
			+\tau
			\norm{
				(\cond_h^n)^{-1/2}\curr_h^{n+1}
			}_{L^2(\domain_h^n)}^2
			+\tau\xi
			\norm{
				\surfvel_h^{n+1}\cdot\conormal_{w,h}^n
			}_{L^2(\partial\interface_h^n)}^2\\
			&\leq
			\mathcal E_h^n
			+\tau
			\inner{
				\density_h^n\force^{n+1}
			}{\vel_h^{n+1}}_{\domain_h^n}.
		\end{aligned}
	\end{equation}
	Thus, $\mathcal E_h^{n+1}\leq\mathcal E_h^n$
	for $\force=\vect0$.
	Exact phase-volume conservation and the
	divergence-free properties of the velocity
	and current density are retained.
	For $\theta_Y=\pi/2$,
	$\mathcal E_h^n=\energy_h^n$ and the Young term
	vanishes, while contact-line dissipation remains.

\begin{figure}[H]
	\centering
	\includegraphics[width=0.75\textwidth]
	{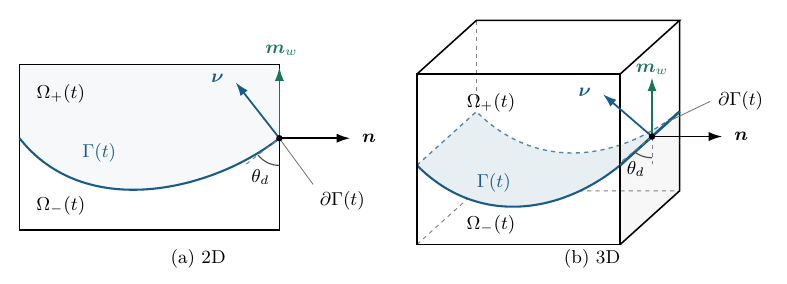}
	\caption{Geometry of an open interface in 2D and 3D.}
	\label{fig:interface-conormal}
\end{figure}

\begin{rem}
	In numerical simulations, 
		remeshing is performed when the mesh quality deteriorates.
		The Piola transfer preserves discrete incompressibility
		during ALE mesh motion with fixed connectivity,
		but the velocity transfer performed during remeshing
		does not guarantee this property and may alter
		the kinetic energy. Thus, the discrete energy
		inequality established above is not guaranteed
		across remeshing steps.
		Future work will focus on divergence-preserving
		transfer of $H(\mathrm{div})$-conforming fields
		between different meshes.
\end{rem}
\endgroup

\begingroup
\raggedbottom
\setlength{\abovedisplayskip}{7pt plus 2pt minus 2pt}
\setlength{\belowdisplayskip}{7pt plus 2pt minus 2pt}
\setlength{\abovedisplayshortskip}{3pt plus 1pt minus 1pt}
\setlength{\belowdisplayshortskip}{5pt plus 1pt minus 1pt}
\edef\NumericalTopNumber{\number\value{topnumber}}
\edef\NumericalBottomNumber{\number\value{bottomnumber}}
\edef\NumericalTotalNumber{\number\value{totalnumber}}
\setcounter{topnumber}{4}
\setcounter{bottomnumber}{3}
\setcounter{totalnumber}{6}
\renewcommand{\topfraction}{0.95}
\renewcommand{\bottomfraction}{0.90}
\renewcommand{\textfraction}{0.06}
\renewcommand{\floatpagefraction}{0.75}
\setlength{\textfloatsep}{10pt plus 2pt minus 2pt}
\setlength{\floatsep}{8pt plus 2pt minus 2pt}
\setlength{\intextsep}{6pt plus 2pt minus 2pt}
\captionsetup{skip=3pt}
\captionsetup[subfloat]{captionskip=2pt,nearskip=2pt,farskip=2pt}
\makeatletter
\setlength{\@fptop}{0pt}
\setlength{\@fpsep}{10pt}
\setlength{\@fpbot}{0pt plus 1fil}
\makeatother
\section{Numerical experiments}\label{sec:numerical}

This section evaluates the proposed method in terms of temporal and spatial convergence, conservation properties, and interface evolution. All simulations are performed using Firedrake, an open-source finite-element software framework. The $\mathrm{BDM}_1/\mathbb P_0$ pair is used for both
$(\vel_h,\pres_h)$ and $(\curr_h,\pot_h)$. The boundary conditions are given separately for each numerical experiment. At each time step, the coupled nonlinear system is solved
by Picard iteration until
\[
\max\left\{
\norm{\vel_h^{(j+1)}-\vel_h^{(j)}}_{L^2(\domain_h^n)},
\norm{\vect X_h^{(j+1)}-\vect X_h^{(j)}}_{L^2(\interface_h^n)}
\right\}
\leq 10^{-11},
\]
where $j$ denotes the iteration index and
$\vect X_h^{(j)}$ is the interface-position iterate. The numerical experiments comprise rising-bubble
and Rayleigh--Taylor instability tests in 2D and 3D,
a 2D Kelvin--Helmholtz instability, and a 3D
shear-flow. Unless otherwise specified, the penalty parameter is set to $\alpha=10$. And to control mesh distortion, remeshing is performed
whenever
\begin{equation*}
		\min_{K\in\mesh_h^n}\min_{\theta\in\Theta(K)}\theta
		\leq \frac{\pi}{18}\quad (d=2),\quad\quad
		\min_{K\in\mesh_h^n}\frac{r(K)}{\bar r(K)}
		\leq 0.005\quad (d=3),
\end{equation*}
unless otherwise stated,
where $\Theta(K)$ is the set of interior angles
of a triangular element $K$, and $r(K)$ and $\bar r(K)$
denote the insphere diameter and the diameter of a tetrahedral element $K$, respectively. We apply local mesh refinement during remeshing, preserving
the discrete interface geometry up to round-off errors
in all but the 3D Rayleigh–Taylor instability.

\subsection{Two-dimensional rising bubbles}
\label{sec:num-rising-bubble}
In this section, a 2D rising bubble is considered. The domain, boundary partition, and initial interface are given by
\begin{equation*}\label{eq:rising-bubble-setup}
	\begin{aligned}
		&\domain=(0,1)^{d-1}\times(0,2),\qquad
		\interface_1=[0,1]^{d-1}\times\{0,2\},\qquad
		\interface_2=\partial\domain\setminus\interface_1,\\
		&\interface(0)=
			\left\{(x,y)\in\domain:\ \left(x-\tfrac12\right)^2+\left(y-\tfrac12\right)^2=\tfrac1{16}\right\}, 
	\end{aligned}
\end{equation*}
with no-slip conditions on $\interface_1$ and
free-slip conditions on $\interface_2$. The physical parameters are listed in Table~\ref{tab:num-bubble-physical-parameters}, and we set \(\vel^0=\vect0\), \(\force=(0,-0.98,0)^\top\), and \(\magfield=(0,0,1)^\top\).

\begin{table}[H]
\centering
\begin{minipage}[t]{0.54\textwidth}
\small\setlength{\tabcolsep}{3pt}
\centering
	\caption{Physical parameters for 2D rising bubble.}
	\label{tab:num-bubble-physical-parameters}
	\begin{tabular}{lcccccc}
		\hline
		 & $\density_+$ & $\density_-$ & $\visc_+$ & $\visc_-$ & $\surften$ & $\kappa$ \\
		\hline
		Case I & $10^3$ & $10^2$ & $10$ & $1$ & $24.5$ & $1$ \\
		Case II & $10^3$ & $1$ & $10$ & $0.1$ & $1.96$ & $1$  \\
		\hline
	\end{tabular}
\end{minipage}\hfill
\begin{minipage}[t]{0.43\textwidth}
\small\setlength{\tabcolsep}{3pt}
\centering
	\caption{Initial mesh information.}
	\label{tab:num-bubble-spatial-meshes}
	\begin{tabular}{lccccc}
		\hline
		Mesh & A & B & C & D & Ref.\\
		\hline
		$N_\Gamma$ & 56 & 80 & 112 & 160 & 268\\
		$N_p$ & 1322 & 2651 & 5015 & 10076 & 29317\\
		$N_e$ & 2536 & 5150 & 9818 & 19850 & 58122\\
		\hline
	\end{tabular}
\end{minipage}
\end{table}

Following \cite[Section~3]{DuanLiYang2022},
we define the center of mass $X_d$,
the rise velocity $V_d$, and
the circularity ($d=2$) or sphericity ($d=3$)
$\mathcal C$ by
\begin{equation}\label{eq:num-bubble-quantities}
	\begin{aligned}
		X_d
		&:=
		\frac{\int_{\domain_{h,-}}x_d\,\dd x}{|\domain_{h,-}|},\quad
		V_d
		:=
		\frac{\int_{\domain_{h,-}}\vel_h\cdot\vect e_d\,\dd x}{|\domain_{h,-}|},\quad
		\mathcal C
		:=
		\begin{cases}
			\displaystyle
			\frac{2\sqrt{\pi|\domain_{h,-}|}}
			{|\interface_h|},
			&d=2,\\[6pt]
			\displaystyle
			\frac{(36\pi)^{1/3}
				|\domain_{h,-}|^{2/3}}
			{|\interface_h|},
			&d=3,
		\end{cases}
	\end{aligned}
\end{equation}
where $\vect e_d$ is the upward vertical
unit vector.
Let $q_{\tau,N_p}$ denote a benchmark quantity computed
with time step $\tau$ on a mesh with $N_p$ vertices.
For $\tau_2\leq\tau_1$, we compare the two solutions at
$t_i=i\tau_2$, $i=1,\ldots,M$, where $M=T/\tau_2$,
using piecewise linear interpolation of the coarser
time history when necessary.
The relative errors are defined by
\begin{equation}\label{eq:num-relative-errors}
	\begin{aligned}
		e_2(\tau_1,\tau_2;N_p)
		&:=
		\left(
		\frac{
			\sum_{i=1}^{M}
			|q_{\tau_1,N_p}(t_i)
			-q_{\tau_2,N_{\mathrm{ref}}}(t_i)|^2
		}{
			\sum_{i=1}^{M}
			|q_{\tau_2,N_{\mathrm{ref}}}(t_i)|^2
		}
		\right)^{1/2},\\
		e_\infty(\tau_1,\tau_2;N_p)
		&:=
		\frac{
			\max_{1\leq i\leq M}
			|q_{\tau_1,N_p}(t_i)
			-q_{\tau_2,N_{\mathrm{ref}}}(t_i)|
		}{
			\max_{1\leq i\leq M}
			|q_{\tau_2,N_{\mathrm{ref}}}(t_i)|
		}.
	\end{aligned}
\end{equation}
The temporal and spatial convergence rates are
evaluated, respectively, as
\begin{equation}\label{eq:num-temporal-rate}
	\begin{aligned}
		p_{\tau,r}
		&:=
		\frac{
			\log\!\left(
			\frac{e_r(4\tau,2\tau;N_{\mathrm{ref}})}
			{e_r(2\tau,\tau;N_{\mathrm{ref}})}
			\right)
		}{\log 2},
		\qquad
		p_{h,r}
		:=
		\frac{
			\log\!\left(
			\frac{e_r(\tau,\tau;N_{p,1})}
			{e_r(\tau,\tau;N_{p,2})}
			\right)
		}{
			\log\sqrt{N_{p,2}/N_{p,1}}
		},
		\quad r\in\{2,\infty\},
	\end{aligned}
\end{equation}
where $N_{p,1}<N_{p,2}<N_{\mathrm{ref}}$. Hereafter, \(N_p\) and \(N_\Gamma\) denote the numbers of vertices on \(\overline{\Omega}\) and \(\Gamma\), respectively, and \(N_e\) denotes the total number of elements. Throughout this section, the absolute relative volume
loss is defined by
$\left|
	\frac{|\domain_{h,-}^0|-|\domain_{h,-}^n|}
	{|\domain_{h,-}^0|}
	\right|, n=0,\ldots,N.$

Two rising-bubble cases are considered: Case I with a small density ratio and Case II with a large density ratio in Table~\ref{tab:num-bubble-physical-parameters}. And the interface evolution and volume, mass, and charge conservation are given for both cases, while temporal and spatial convergence are assessed for Case I.

Table~\ref{tab:num-bubble-temporal-errors}
shows the temporal and spatial errors and convergence rates,
computed using \eqref{eq:num-relative-errors} and
\eqref{eq:num-temporal-rate}.
Temporal convergence is assessed on the reference mesh in
Table~\ref{tab:num-bubble-spatial-meshes}
with $\tau=2^{-j}$, $j=6,\ldots,10$. And
the spatial convergence is assessed on meshes A--D at $\tau=1/400$,
with the solution on the mesh
($N_{\mathrm{ref}}=29317$) as the reference solution.
The results indicate approximately first-order temporal
and at least first-order spatial convergence
for $\mathcal C$, $X_d$, and $V_d$. Figure~\ref{fig:num-bubble-temporal-quantities}
compares the evolution of $\mathcal C$, $X_d$, $V_d$,
and the energy for different time steps, with no
remeshing triggered in any of these runs and hence
no energy perturbations from the associated solution transfer.

For Cases I and II in
Table~\ref{tab:num-bubble-physical-parameters},
we use $(\tau,N_\Gamma)=(1/400,64)$ and $(1/1000,160)$,
respectively.
Figures~\ref{fig:num-bubble-small-evolution}
and~\ref{fig:num-bubble-large-evolution}
show the interface and velocity evolution at
$t=0,1,2,3$.
The bubble in Case I develops a flattened lower surface,
whereas Case II exhibits stronger deformation
and an indented lower interface.
The volume errors and the velocity and current divergence norms in Figure~\ref{fig:num-bubble-small-conservation} remain at the round-off level, confirming exact volume, mass, and charge conservation in both cases.
Finally, Figure~\ref{fig:num-bubble-spatial-interfaces}
compares the interfaces obtained on two different meshes
at $T=3$.
\begin{table}[H]
	\centering
	\caption{Temporal and spatial errors and convergence rates.}
	\label{tab:num-bubble-temporal-errors}
	\label{tab:num-bubble-spatial-errors}
	\small
	\setlength{\tabcolsep}{1.7pt}
	\begin{tabular}{@{}c ccccc @{\hspace{1em}} ccccc@{}}
		\hline
		\multirow{2}{*}{Quantity}
		& \multicolumn{5}{c}{Temporal convergence}
		& \multicolumn{5}{c}{Spatial convergence}\\
		\cmidrule(lr){2-6}\cmidrule(lr){7-11}
		& $(2\tau,\tau)$ & $e_2$ & Rate & $e_\infty$ & Rate
		& $N_p$ & $e_2$ & Rate & $e_\infty$ & Rate\\
		\hline
		\multirow{4}{*}{$\mathcal C$}
		& $(1/64,1/128)$     & 4.11e-04 & --   & 7.92e-04 & --
		& 1322    & 2.99e-04 & --   & 5.02e-04 & --\\
		& $(1/128,1/256)$     & 2.07e-04 & 0.99 & 4.00e-04 & 0.98
		& 2651    & 1.81e-04 & 1.45 & 2.34e-04 & 2.19\\
		& $(1/256,1/512)$     & 1.04e-04 & 1.00 & 2.01e-04 & 0.99
		& 5015    & 7.36e-05 & 2.83 & 1.08e-04 & 2.42\\
		& $(1/512,1/1024)$    & 5.16e-05 & 1.01 & 1.00e-04 & 1.00
		& 10076   & 3.40e-05 & 2.21 & 7.38e-05 & 1.10\\
		\hline
		\multirow{4}{*}{$X_d$}
		& $(1/64,1/128)$     & 8.72e-04 & --   & 7.68e-04 & --
		& 1322    & 1.38e-03 & --   & 2.51e-03 & --\\
		& $(1/128,1/256)$     & 4.33e-04 & 1.01 & 3.81e-04 & 1.01
		& 2651    & 7.15e-04 & 1.90 & 1.29e-03 & 1.92\\
		& $(1/256,1/512)$     & 2.16e-04 & 1.01 & 1.90e-04 & 1.01
		& 5015    & 3.19e-04 & 2.53 & 5.77e-04 & 2.52\\
		& $(1/512,1/1024)$    & 1.08e-04 & 1.00 & 9.47e-05 & 1.00
		& 10076   & 1.32e-04 & 2.53 & 2.45e-04 & 2.45\\
		\hline
		\multirow{4}{*}{$V_d$}
		& $(1/64,1/128)$     & 9.84e-04 & --   & 1.89e-03 & --
		& 1322    & 6.05e-03 & --   & 8.15e-03 & --\\
		& $(1/128,1/256)$     & 4.98e-04 & 0.98 & 9.40e-04 & 1.00
		& 2651    & 3.09e-03 & 1.93 & 4.03e-03 & 2.02\\
		& $(1/256,1/512)$     & 2.50e-04 & 0.99 & 4.69e-04 & 1.00
		& 5015    & 1.39e-03 & 2.51 & 1.83e-03 & 2.48\\
		& $(1/512,1/1024)$    & 1.25e-04 & 1.00 & 2.34e-04 & 1.00
		& 10076   & 5.96e-04 & 2.43 & 8.79e-04 & 2.10\\
		\hline
	\end{tabular}
\end{table}

\begin{figure}[H]
    \centering
    \subfloat[]{\includegraphics[width=0.43\textwidth]
        {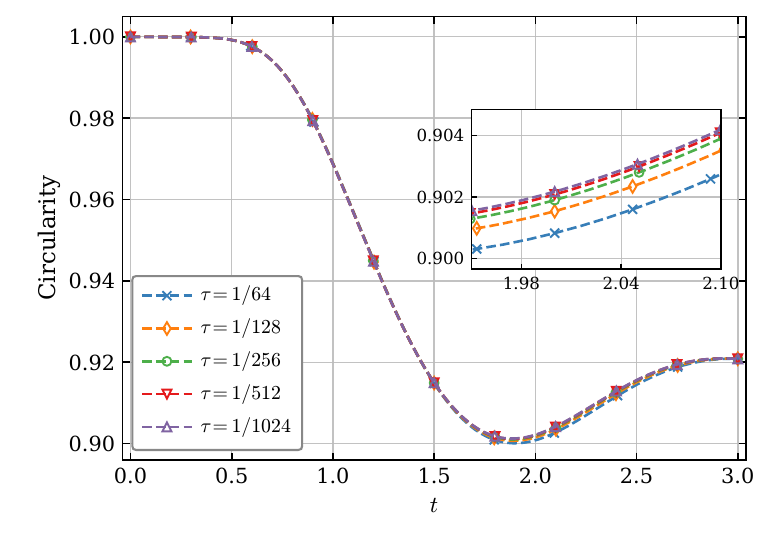}}\hspace{0.035\textwidth}
    \subfloat[]{\includegraphics[width=0.43\textwidth]
        {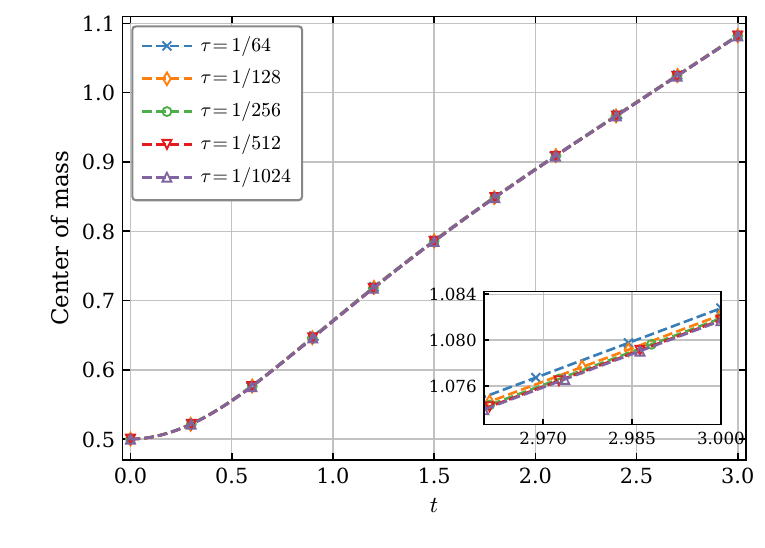}}\\[1ex]
    \subfloat[]{\includegraphics[width=0.43\textwidth]
        {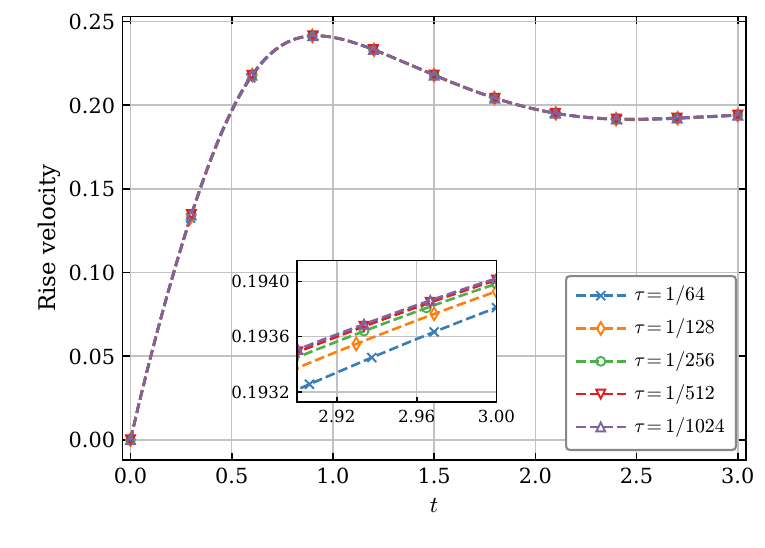}}\hspace{0.035\textwidth}
    \subfloat[]{\includegraphics[width=0.43\textwidth]
        {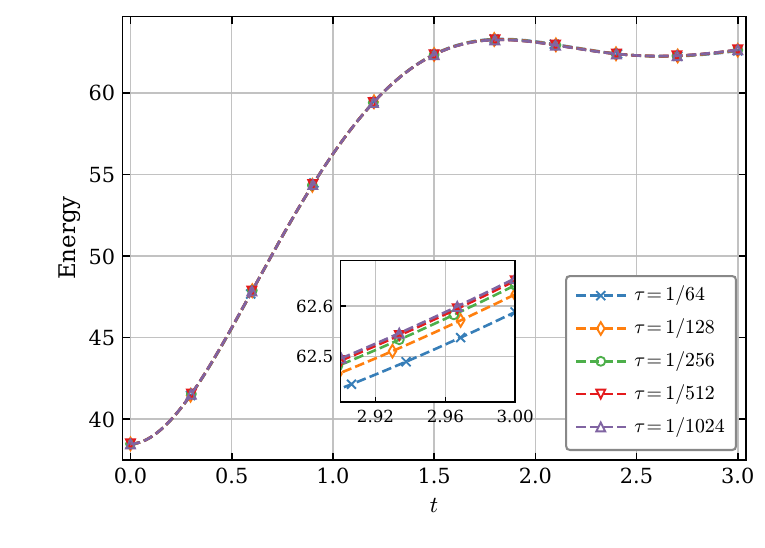}}
    \caption{Case I: benchmark quantities at different time steps.}
    \label{fig:num-bubble-temporal-quantities}
\end{figure}

\begin{figure}[H]
	\centering
	\subfloat[$t=0$]{\includegraphics[width=0.18\textwidth]
		{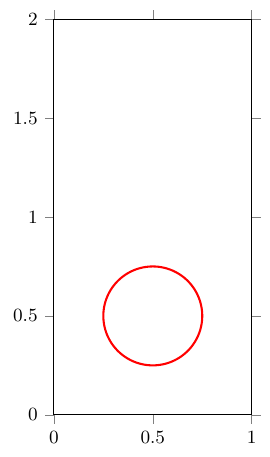}}\hspace{0.025\textwidth}
	\subfloat[$t=1$]{\includegraphics[width=0.18\textwidth]
		{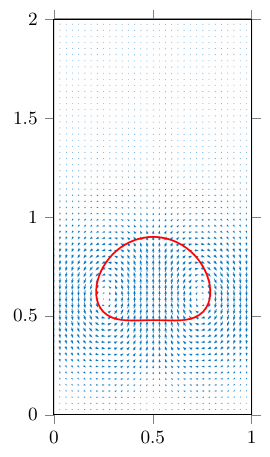}}\hspace{0.025\textwidth}
	\subfloat[$t=2$]{\includegraphics[width=0.18\textwidth]
		{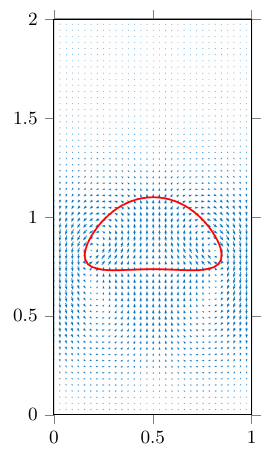}}\hspace{0.025\textwidth}
	\subfloat[$t=3$]{\includegraphics[width=0.18\textwidth]
		{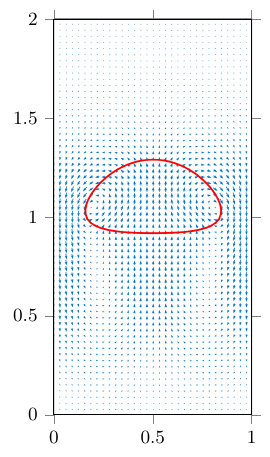}}
	\caption{Small-density-ratio rising bubble for Case I: interface (red)
		and velocity directions (blue) at $t=0,1,2,3$.}
	\label{fig:num-bubble-small-evolution}
\end{figure}

\begin{figure}[H]
	\centering
	\subfloat[$t=0$]{\includegraphics[width=0.18\textwidth]{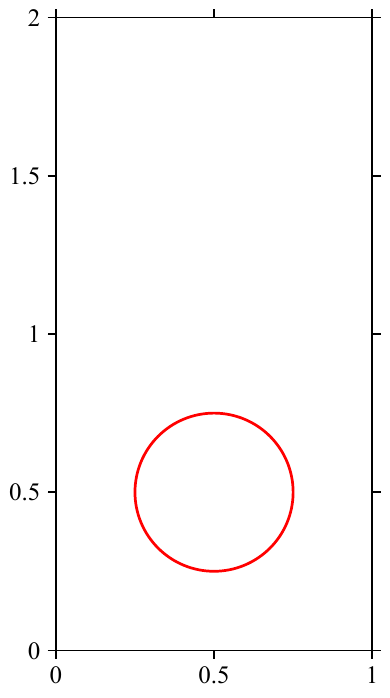}}\hspace{0.025\textwidth}
	\subfloat[$t=1$]{\includegraphics[width=0.18\textwidth]{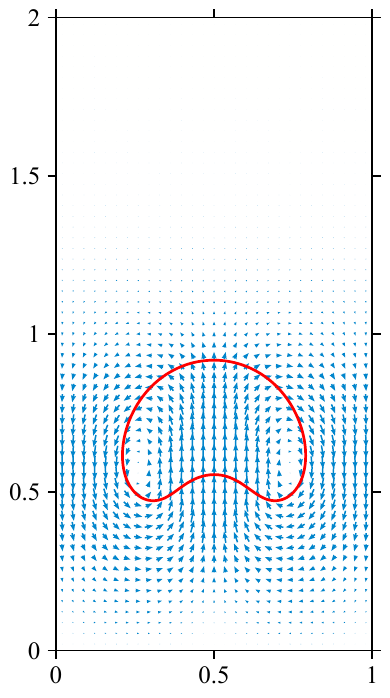}}\hspace{0.025\textwidth}
	\subfloat[$t=2$]{\includegraphics[width=0.18\textwidth]{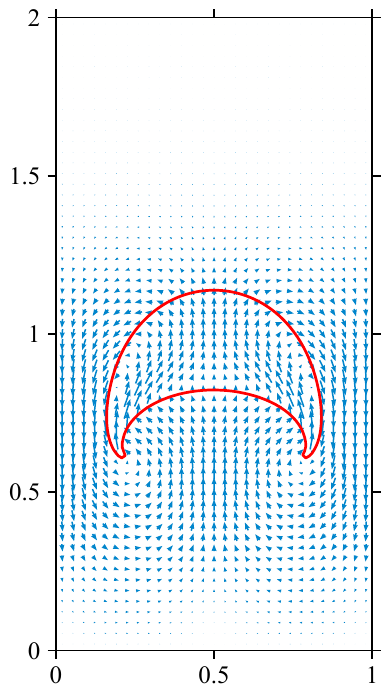}}\hspace{0.025\textwidth}
	\subfloat[$t=3$]{\includegraphics[width=0.18\textwidth]{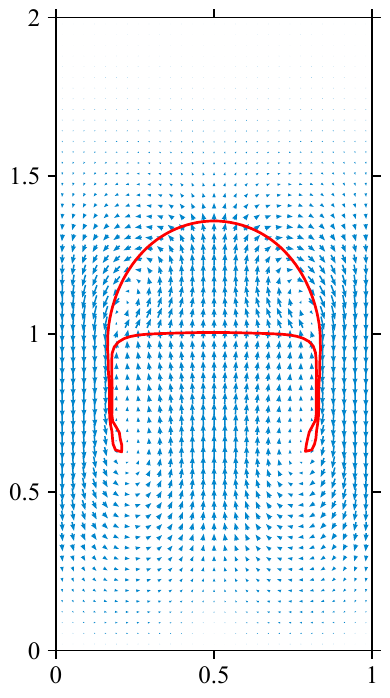}}
	\caption{Large-density-ratio rising bubble for Case II: interface (red)
		and velocity directions (blue) at $t=0,1,2,3$.}
	\label{fig:num-bubble-large-evolution}
\end{figure}

\begin{figure}[H]
	\centering
	\subfloat[Case I]{\includegraphics[width=0.44\textwidth]{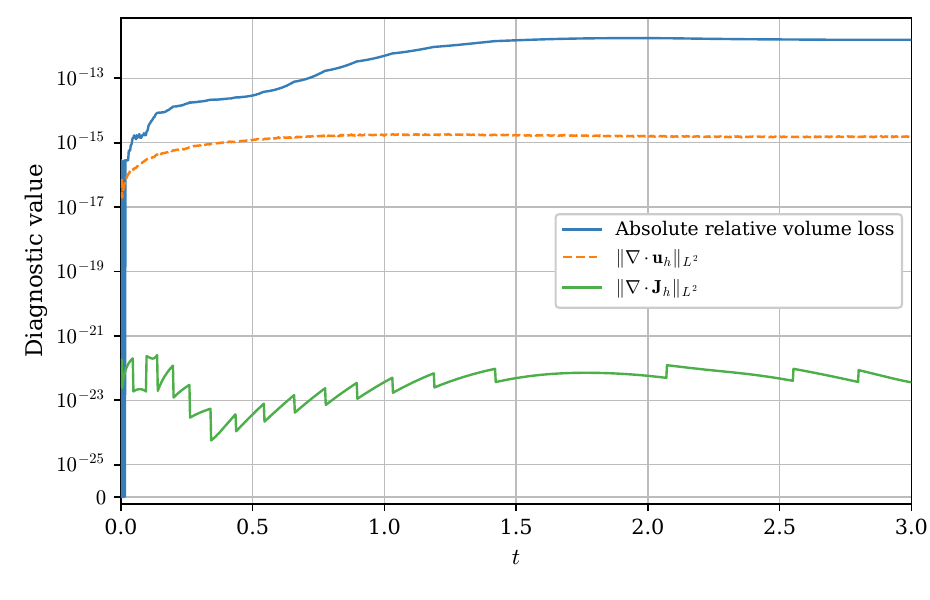}}\hspace{0.035\textwidth}
	\subfloat[Case II]{\includegraphics[width=0.44\textwidth]{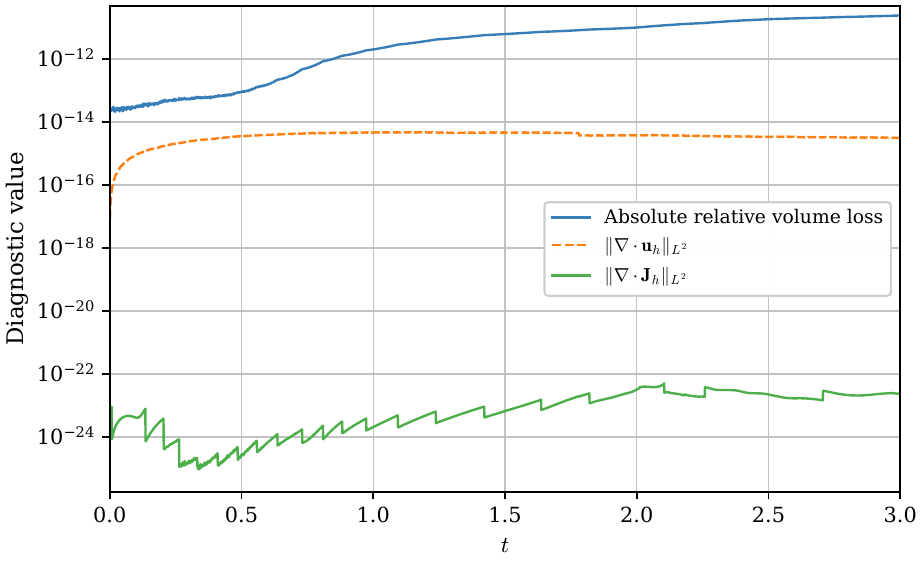}}
	\caption{Absolute relative volume loss errors and divergence norms for Cases I and II.}
	\label{fig:num-bubble-small-conservation}
\end{figure}

\begin{figure}[H]
	\centering
	\subfloat[Case I, $t=3.0$]{%
		\includegraphics[height=0.28\textwidth]
		{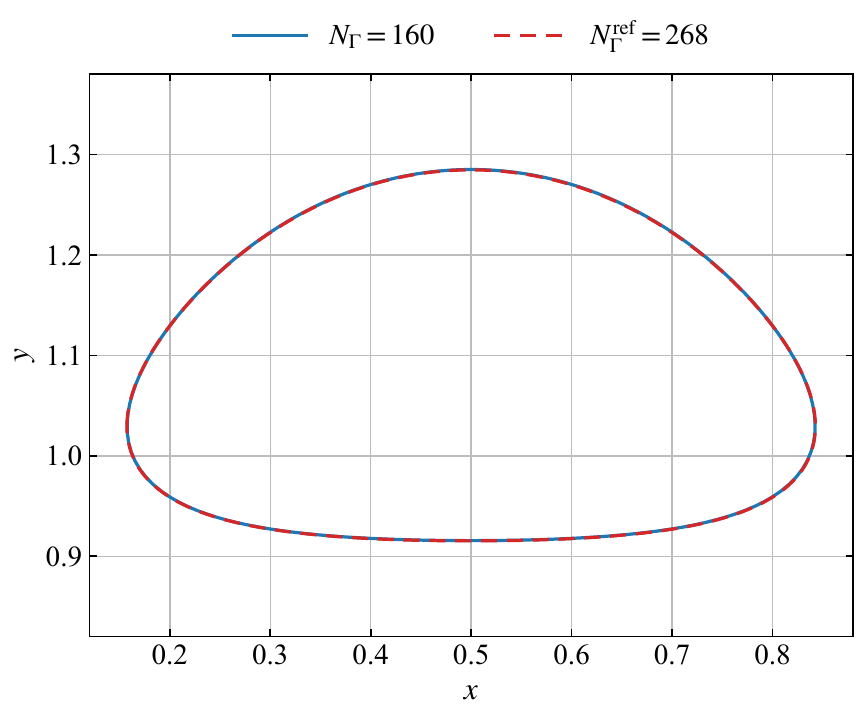}}
	\hspace{0.04\textwidth}
		\subfloat[Case II, $t=3.0$]{%
			\includegraphics[height=0.28\textwidth]
			{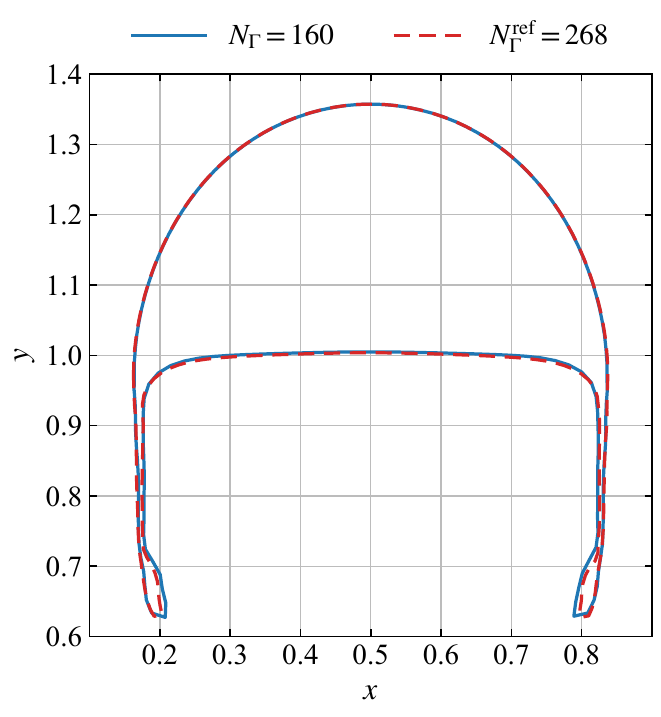}}
	\caption{Interface shapes for Cases I and II.}
	\label{fig:num-bubble-spatial-interfaces}
\end{figure}

\Needspace{4\baselineskip}
\subsection{Kelvin--Helmholtz instability}
\label{sec:num-kh}
We consider the 2D Kelvin--Helmholtz instability of a rotating
inclusion with a closed interface in $\domain=(-\tfrac12,\tfrac12)^2$.
The physical parameters are
$\density_-=1.01$, $\density_+=1$, $\visc_\pm=5\times10^{-4}$,
$\cond_\pm=1$, $\surften=10^{-4}$, $\magfield=(0,0,1)^\top$,
and $\force=\vect0$.
We use $\tau=2.5\times10^{-3}$ up to $T=2.5$, with an initial
mesh comprising $7798$ triangles and $158$ interface edges.
The initial data are
\[
\interface(0)=\{(x,y)\in\domain:r=r_0(\theta)\},
\qquad
\vel^0=(-\partial_y\psi,\partial_x\psi,0)^\top,
\]
where $r_0(\theta)=R+a\cos(4\theta)$ and $(r,\theta)$ are polar
coordinates centred at the origin. Set
$R=0.25$, $a=0.01$, $U=0.5$, $\varepsilon=0.01$, and $r_c=0.06$,
and define
\[
\begin{aligned}
S(q)&:=
\begin{cases}
	0, & q\leq0,\\
	10q^3-15q^4+6q^5, & 0<q<1,\\
	1, & q\geq1,
\end{cases}
G_\varepsilon(s):=
\int_{-\varepsilon}^{s}
S\!\left(\frac{q+\varepsilon}{2\varepsilon}\right)
\dd q,\\
B(r)&:=1-\frac{1}{2}\left[
S\left(\frac{r-0.06}{0.17}\right)
+S\left(\frac{r-0.27}{0.23}\right)
\right].
\end{aligned}
\]
The stream function is
\[
\psi(r,\theta):=
U\begin{cases}
	\displaystyle
	\frac{r_c}{16}
	\left[
	5+15\left(\frac r{r_c}\right)^2
	-5\left(\frac r{r_c}\right)^4
	+\left(\frac r{r_c}\right)^6
	\right]-R,
	& 0\leq r<r_c,\\[2mm]
	-G_\varepsilon\!\bigl(r_0(\theta)-r\bigr)
	+a\cos(4\theta)B(r),
	& r\geq r_c.
\end{cases}
\]
Here $\varepsilon$ is the radial half-width of the
velocity shear layer, and $r_c$ is the core
regularization radius.
We impose free-slip and electrically insulating conditions
on the entire boundary:
\[
\vel\cdot\wallnormal=0,\qquad
\bigl(\strain(\vel)\wallnormal\bigr)\cdot\vect\tau=0,
\qquad
\curr\cdot\wallnormal=0.
\]
Figure~\ref{fig:num-kh-closed-evolution} shows the interface
developing four rotating arms. The inner fluid is coloured red,
the outer fluid blue, and the interface white.
The maximum absolute relative volume loss is approximately
$1.01\times10^{-11}$, while the $L^2$ norms of the velocity and
current divergences remain below $6\times10^{-14}$ and
$4\times10^{-23}$, respectively.

\begin{figure}[!htbp]
    \centering
    \subfloat[$t=0$]{\includegraphics[width=0.22\textwidth]
        {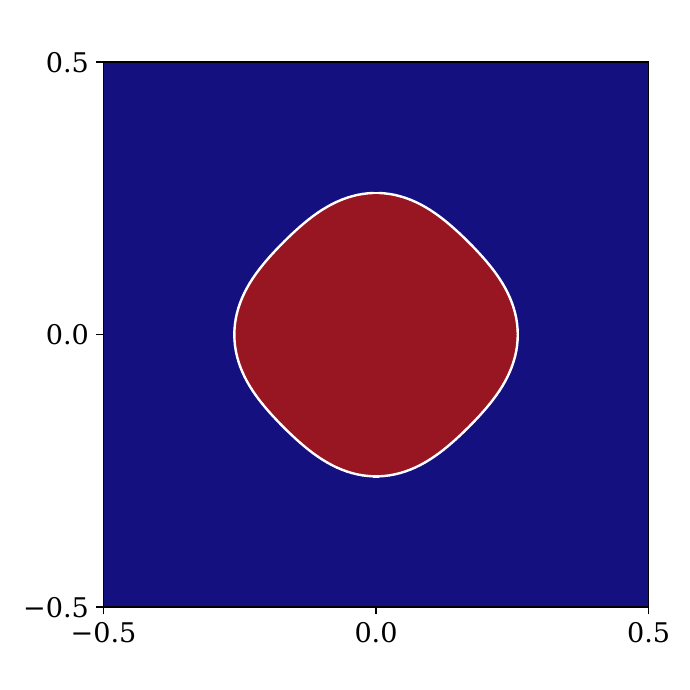}}\hfill
    \subfloat[$t=1$]{\includegraphics[width=0.22\textwidth]
        {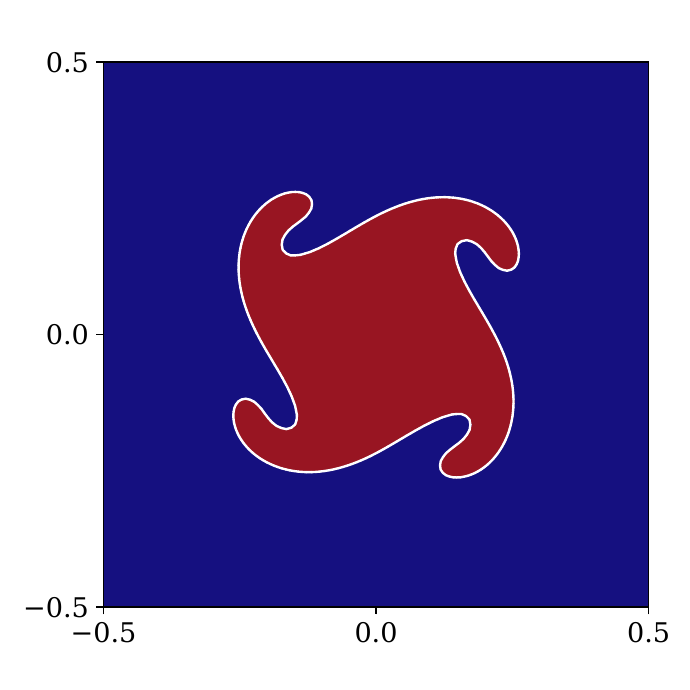}}\hfill
    \subfloat[$t=2$]{\includegraphics[width=0.22\textwidth]
        {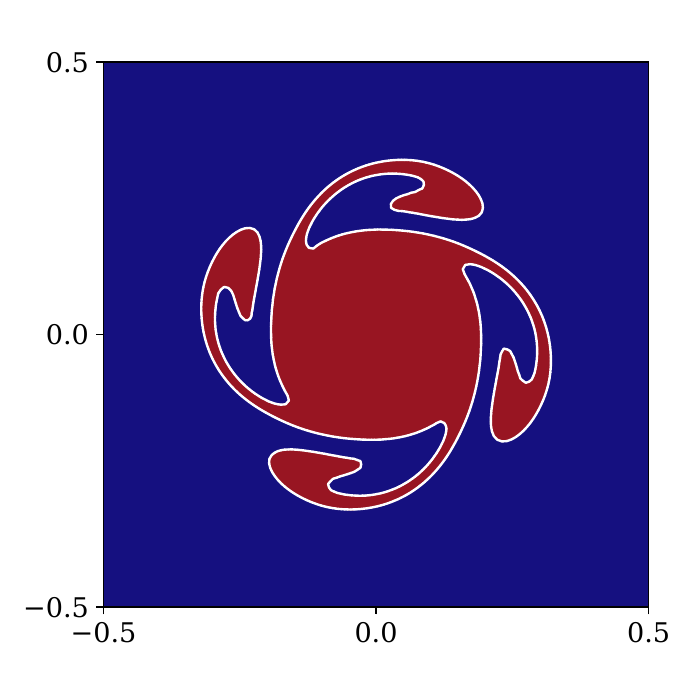}}\hfill
    \subfloat[$t=2.5$]{\includegraphics[width=0.22\textwidth]
        {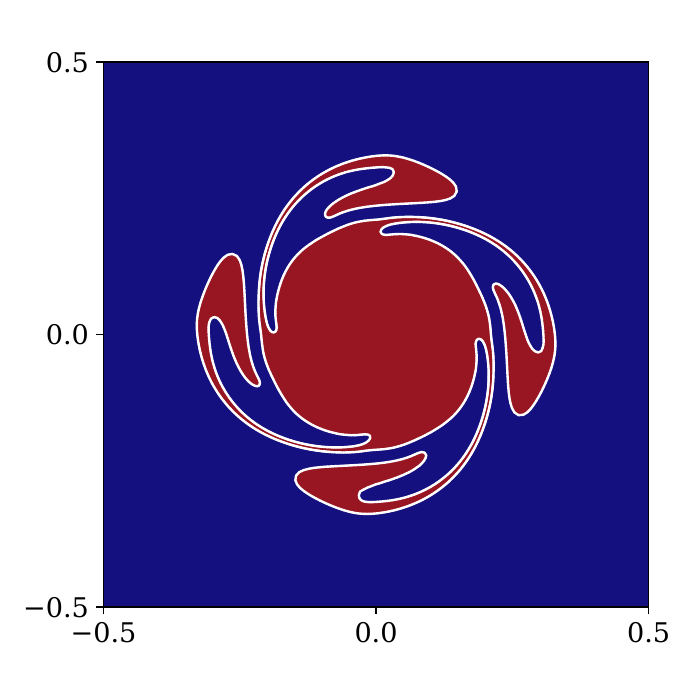}}
    \caption{Closed-interface Kelvin--Helmholtz evolution.}
    \label{fig:num-kh-closed-evolution}
\end{figure}

\Needspace{4\baselineskip}
\subsection{Rayleigh--Taylor instability in 2D}
\label{sec:num-rt}
The two-dimensional Rayleigh--Taylor instability is considered in
$\domain=(0,1)\times(0,4)$, with the initial data
\[
	\interface(0)=\{(x,y)\in\domain:y=2+0.1\cos(2\pi x)\},
	\qquad \vel^0=\vect0.
\]
The physical parameters are
$\density_-=1$, $\density_+=3$, $\visc_\pm=5\times10^{-3}$,
$\cond_\pm=1$, $\surften=10^{-2}$,
$\magfield=(0,0,1)^\top$, and $\force=(0,-10,0)^\top$.
We use $\tau=10^{-3}$ and the initial mesh comprising
$N_e=66424$ triangles and $240$ interface edges,
with periodic boundary conditions in the $x$-direction
and free-slip, electrically insulating conditions
on $[0,1]\times\{0,4\}$:
\[
	\vel\cdot\wallnormal=0,
	\qquad
	\bigl(\strain(\vel)\wallnormal\bigr)\cdot\vect \tau=0,
	\qquad
	\curr\cdot\wallnormal=0.
\]

Figure~\ref{fig:num-rt-evolution} shows the interface evolution
at $t=0.02,0.4,0.6,0.8,1,1.22$, with the light fluid in red,
the heavy fluid in blue, and the interface in white. And
the interface stretches and rolls up as the heavy fluid descends.
Up to $t=1.22$, the absolute relative volume loss stays below $2\times10^{-12}$, while the velocity and current divergence norms remain below $8\times10^{-14}$ and $2\times10^{-22}$, respectively.
\begin{figure}[!htbp]
	\centering
	\subfloat[$t=0.02$]{\includegraphics[width=0.122\textwidth]
		{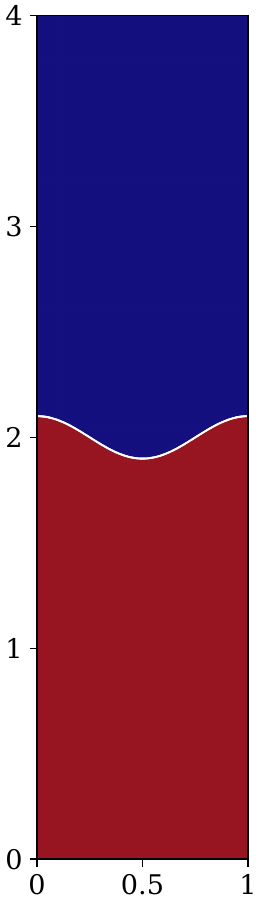}}\hspace{0.018\textwidth}
	\subfloat[$t=0.4$]{\includegraphics[width=0.122\textwidth]
		{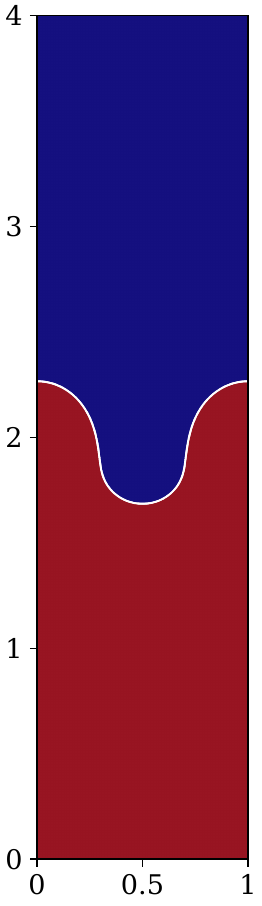}}\hspace{0.018\textwidth}
	\subfloat[$t=0.6$]{\includegraphics[width=0.122\textwidth]
		{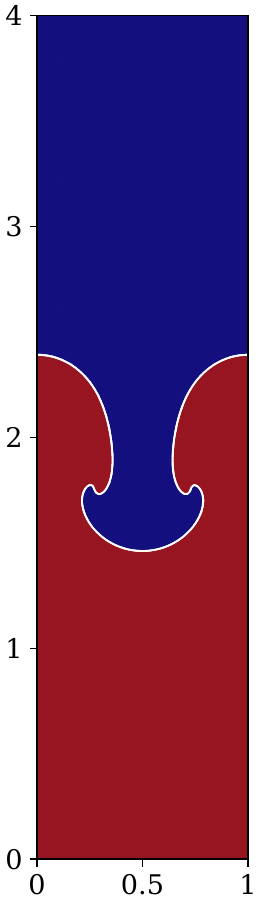}}\hspace{0.018\textwidth}
	\subfloat[$t=0.8$]{\includegraphics[width=0.122\textwidth]
		{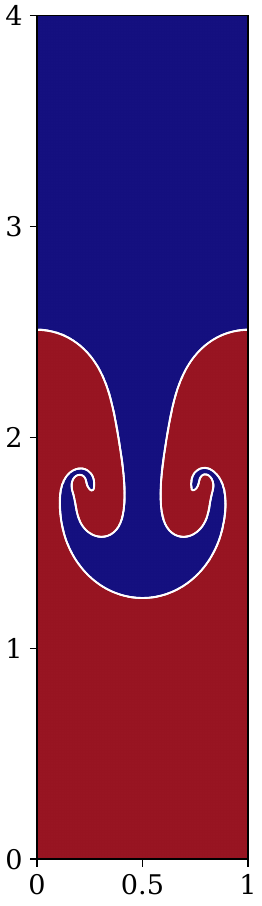}}\hspace{0.018\textwidth}
	\subfloat[$t=1$]{\includegraphics[width=0.122\textwidth]
		{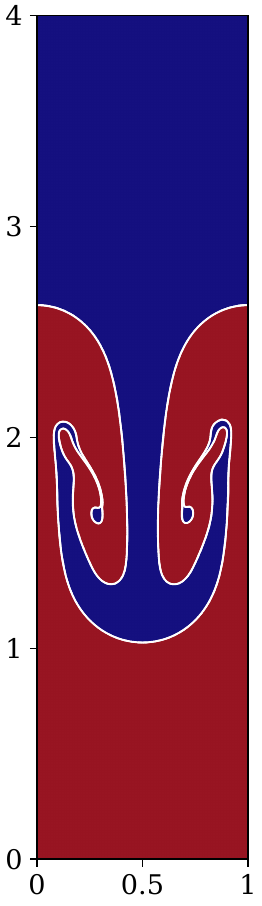}}\hspace{0.018\textwidth}
	\subfloat[$t=1.22$]{\includegraphics[width=0.122\textwidth]
		{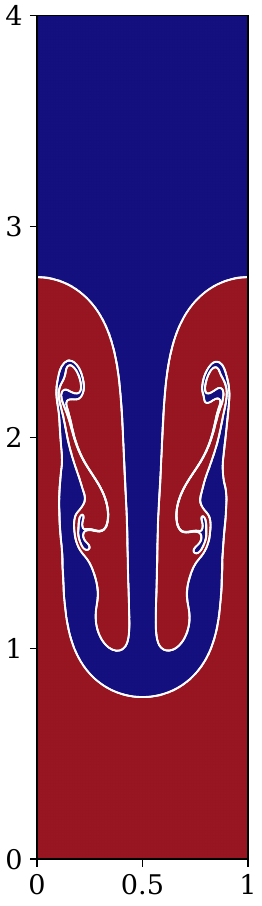}}
	\caption{The interface evolution for the Rayleigh--Taylor instability in 2D.}
	\label{fig:num-rt-evolution}
\end{figure}

\Needspace{4\baselineskip}
\subsection{Three-dimensional bubble rise under magnetic field}
\label{sec:num-magnetic-bubble-3d}
We consider three-dimensional bubble rise under horizontal magnetic fields $\magfield=(7,0,0)^\top\,\mathrm{T}$
and vertical magnetic fields $\magfield=(0,0,7)^\top\,\mathrm{T}$, following
\cite[Section~4.2]{WangLiXiaXu2025}.
The computational domain and initial data are
\[
\begin{aligned}
	\domain&=(0,1)^2\times(0,2),\qquad
	\interface(0)&=\{\vect x\in\domain:
	|\vect x-(0.5,0.5,0.5)^\top|=0.25\},\qquad \vel^0=\vect0,
\end{aligned}
\]
where lengths are measured in metres.
The gas and liquid parameters are listed in
Table~\ref{tab:num-magnetic-bubble-parameters},
with $\surften=1.96\,\mathrm{N}/\mathrm{m}$,
$\force=(0,0,-0.98)^\top\,\mathrm{m}/\mathrm{s}^2.$
\begin{table}[!htbp]
	\centering
	\caption{Physical parameters for the three-dimensional
		rising bubble.}
	\label{tab:num-magnetic-bubble-parameters}
	\begin{tabular}{lccc}
		\hline
		Phase
		& $\density\;(\mathrm{kg}/\mathrm{m}^3)$
		& $\visc\;(\mathrm{Pa}\cdot\mathrm{s})$
		& $\cond\;(\mathrm{S}/\mathrm{m})$ \\
		\hline
		Gas ($-$)    & 1    & 0.1 & 1    \\
		Liquid ($+$) & 1000 & 10  & 1000 \\
		\hline
	\end{tabular}
\end{table}
In the implementation, $(\density,\visc,\surften)$
are divided by
$\density_{\mathrm r}=1000\,\mathrm{kg}/\mathrm{m}^3$,
and $(\cond,\curr)$ by
$\cond_{\mathrm r}=1000\,\mathrm{S}/\mathrm{m}$,
without rescaling space or time. We impose no-slip and electrically insulating conditions,
$\vel=\vect0$ and $\curr\cdot\wallnormal=0$,
on $\partial\domain$.
Both computations use $\tau=1/400\,\mathrm{s}$ up to
$T=3\,\mathrm{s}$, with the same initial mesh comprising
$53222$ tetrahedra and $4738$ interface triangles.

Figure~\ref{fig:num-magnetic-bubble-evolution} compares
the interface evolution under horizontal and vertical
magnetic fields.
The bubble becomes vertically elongated in the vertical field, whereas the horizontal field produces a flatter bubble.
For the horizontal and vertical magnetic fields, the maximum absolute relative volume losses are approximately $4.15\times10^{-11}$ and $5.62\times10^{-11}$, respectively. With the scaling used in the implementation, both the velocity and current divergence norms remain below $10^{-15}$. 

\begin{figure}[!htbp]
\centering
\subfloat[$t=1$]{\begin{minipage}[c][0.305\textwidth][c]{0.244\textwidth}\centering
\includegraphics[width=\linewidth,trim=32bp 4bp 11bp 25bp,clip]{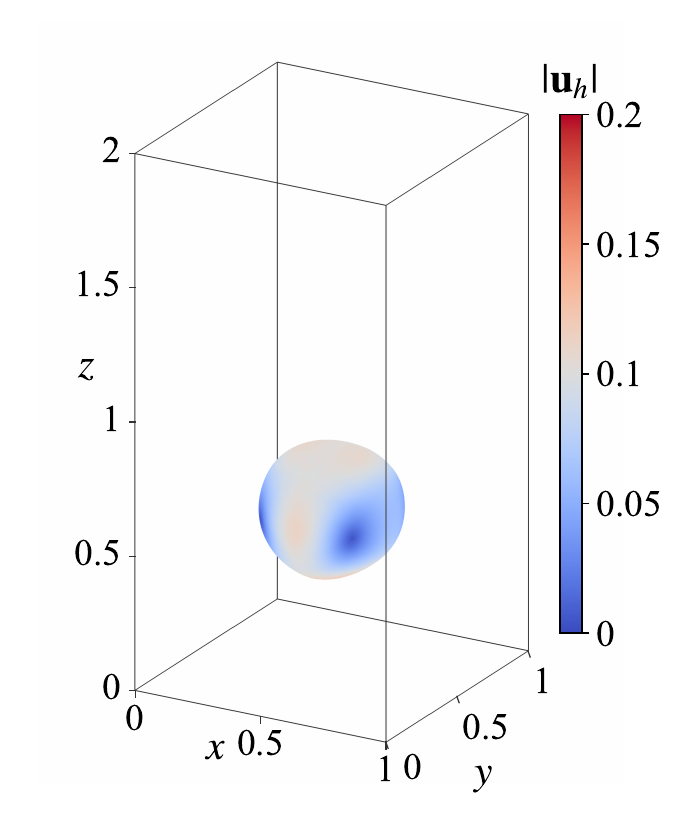}\end{minipage}}\hfill
\subfloat[$t=2$]{\begin{minipage}[c][0.305\textwidth][c]{0.244\textwidth}\centering
\includegraphics[width=\linewidth,trim=32bp 4bp 11bp 25bp,clip]{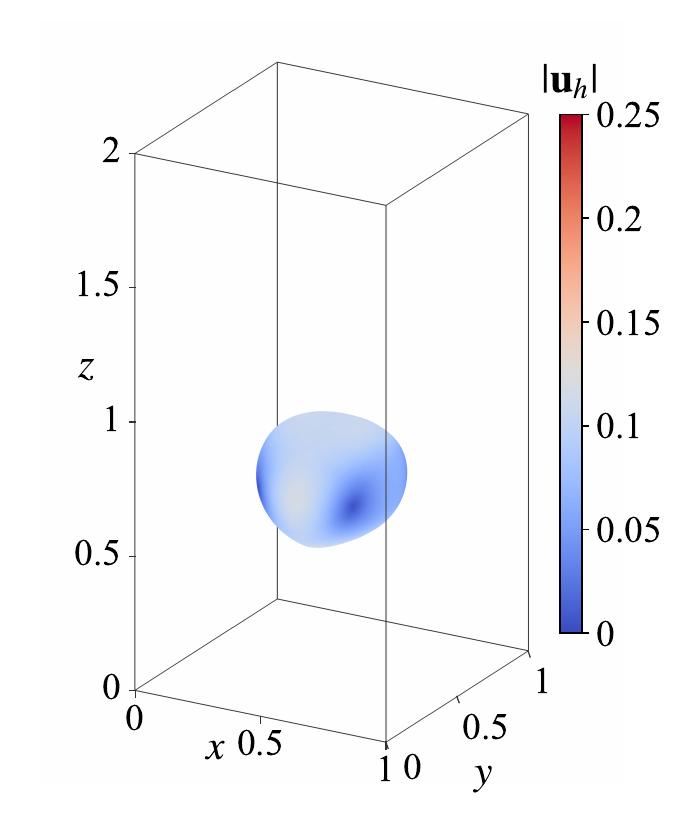}\end{minipage}}\hfill
\subfloat[$t=3$]{\begin{minipage}[c][0.305\textwidth][c]{0.244\textwidth}\centering
\includegraphics[width=\linewidth,trim=32bp 4bp 11bp 25bp,clip]{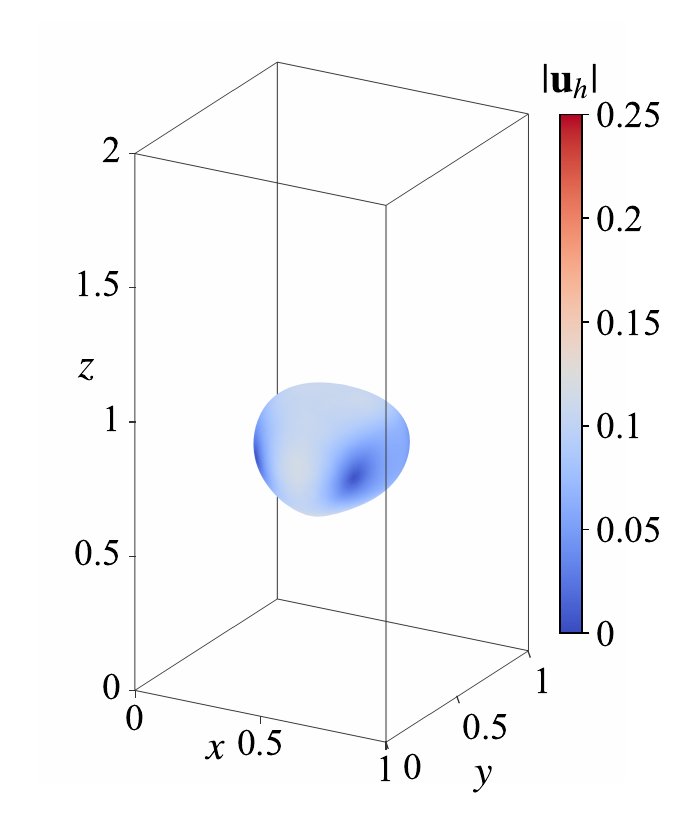}\end{minipage}}\hfill
\subfloat[Cross-sections, $t=3$]{\begin{minipage}[c][0.305\textwidth][c]{0.244\textwidth}\centering
\includegraphics[height=1.238\linewidth]{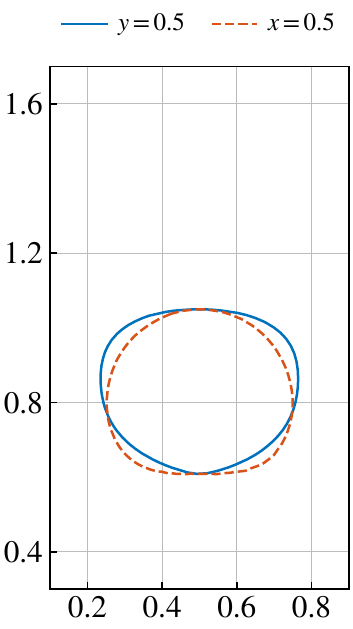}\end{minipage}}\\[0.4ex]
\subfloat[$t=1$]{\begin{minipage}[c][0.305\textwidth][c]{0.244\textwidth}\centering
\includegraphics[width=\linewidth,trim=32bp 4bp 11bp 25bp,clip]{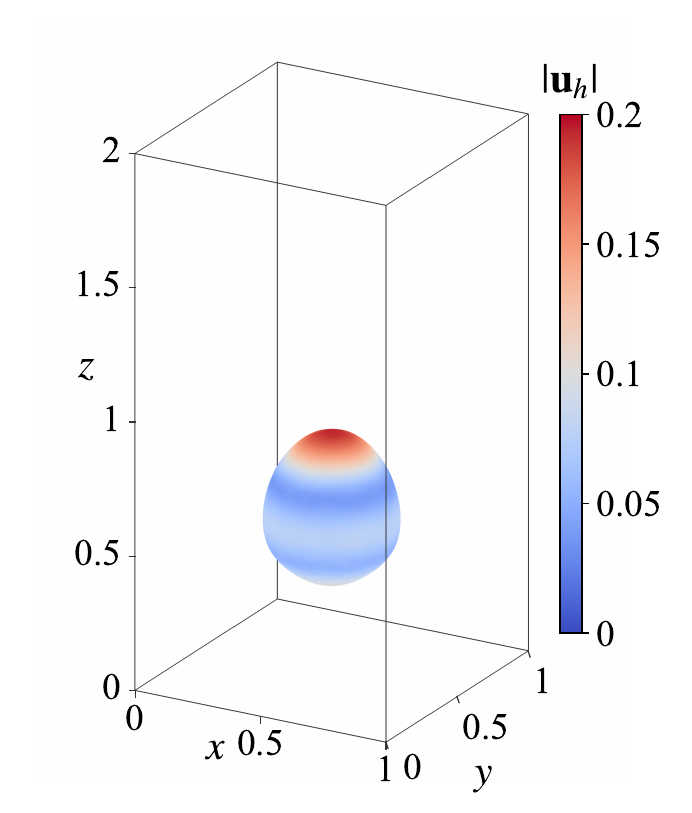}\end{minipage}}\hfill
\subfloat[$t=2$]{\begin{minipage}[c][0.305\textwidth][c]{0.244\textwidth}\centering
\includegraphics[width=\linewidth,trim=32bp 4bp 11bp 25bp,clip]{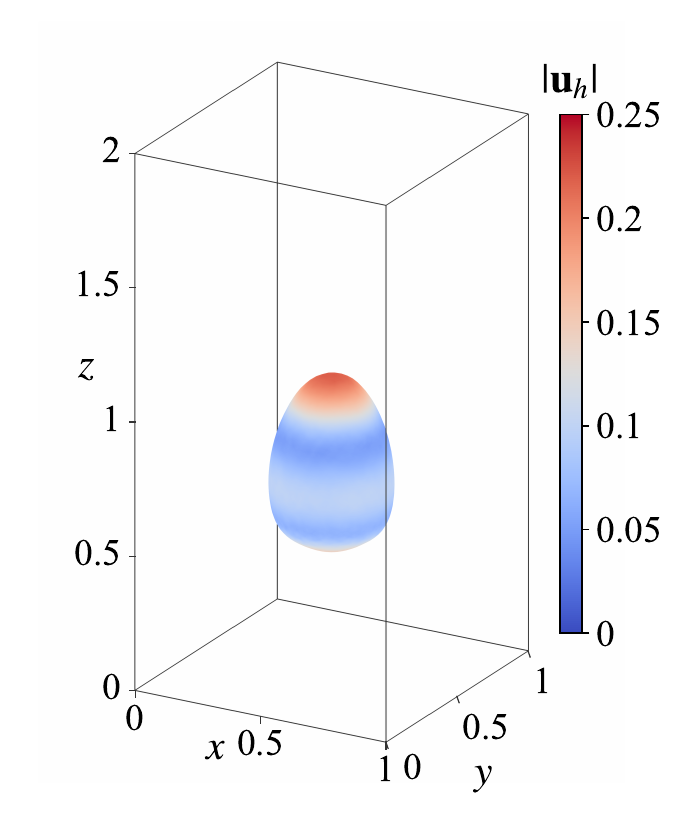}\end{minipage}}\hfill
\subfloat[$t=3$]{\begin{minipage}[c][0.305\textwidth][c]{0.244\textwidth}\centering
\includegraphics[width=\linewidth,trim=32bp 4bp 11bp 25bp,clip]{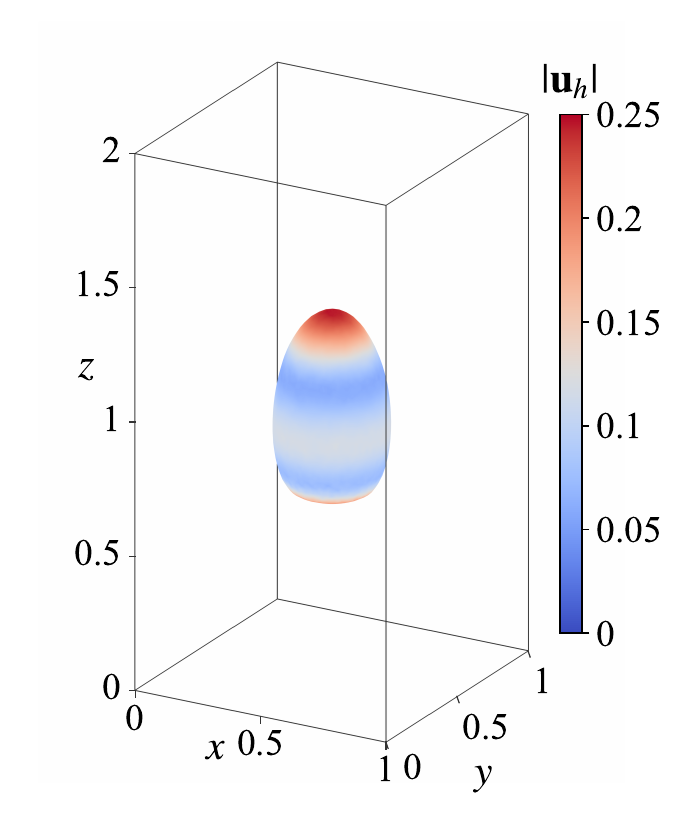}\end{minipage}}\hfill
\subfloat[Cross-sections, $t=3$]{\begin{minipage}[c][0.305\textwidth][c]{0.244\textwidth}\centering
\includegraphics[height=1.238\linewidth]{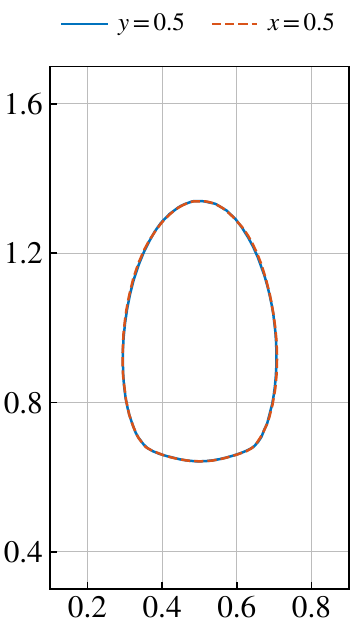}\end{minipage}}
\caption{Three-dimensional bubble rise under horizontal (top) and vertical (bottom) magnetic fields: interface evolution (first three columns) and cross-sections at $t=3$ (last column), in the planes $y=0.5$ (blue solid) and $x=0.5$ (red dashed).}
\label{fig:num-magnetic-bubble-evolution}
\end{figure}

\Needspace{4\baselineskip}
\subsection{Three-dimensional shear flow}
\label{sec:num-shear-3d}
In this example, we consider a three-dimensional shear flow
in $\domain=(-5,5)\times(-2,2)^2$, with
\begin{equation*}\label{eq:num-shear-3d-setup}
	\interface(0)=\{\vect x\in\domain:|\vect x|=1\},
	\qquad \vel^0=(z/2,0,0)^\top.
\end{equation*}
The physical parameters are
$\density_\pm=\cond_\pm=1$, $\visc_\pm=0.1$,
$\surften=0.2$, $\magfield=(1,0,0)^\top$,
and $\force=\vect0$.
We take $\vel=\vel^0$ and $\curr\cdot\wallnormal=0$
on $\partial\domain$ and use $\tau=10^{-2}$ up to $T=8$,
with an initial mesh comprising $87315$ tetrahedra
and $6912$ interface triangles.

Figure~\ref{fig:num-shear-3d-evolution} shows the interface
elongating and tilting in the shear plane over time.
Over $0\leq t\leq8$, the maximum absolute relative volume loss is approximately $6.13\times10^{-13}$, with velocity and current divergence norms below $10^{-14}$ and $2\times10^{-16}$, respectively.

\begin{figure}[!htbp]
	\centering
	\subfloat[$t=0$]{\includegraphics[width=0.326\textwidth,trim=25bp 9bp 25bp 12bp,clip]
		{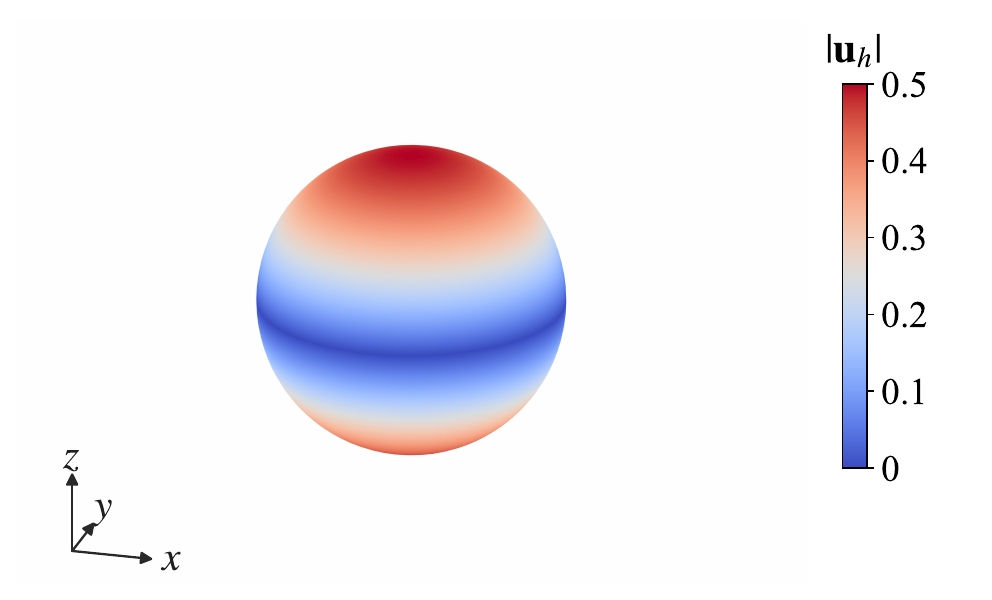}}\hfill
	\subfloat[$t=4$]{\includegraphics[width=0.326\textwidth,trim=25bp 9bp 25bp 12bp,clip]
		{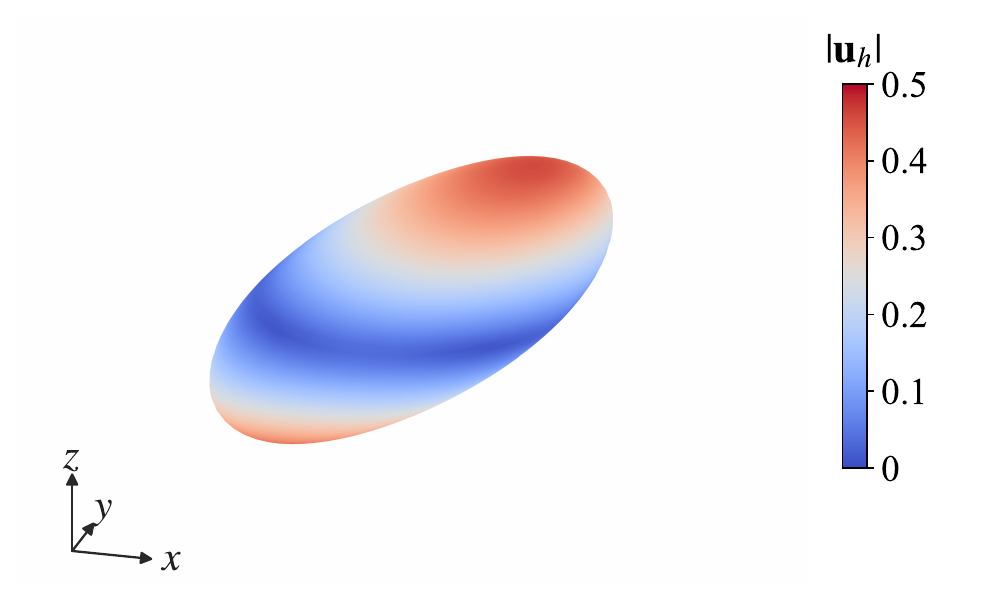}}\hfill
	\subfloat[$t=8$]{\includegraphics[width=0.326\textwidth,trim=25bp 9bp 25bp 12bp,clip]
		{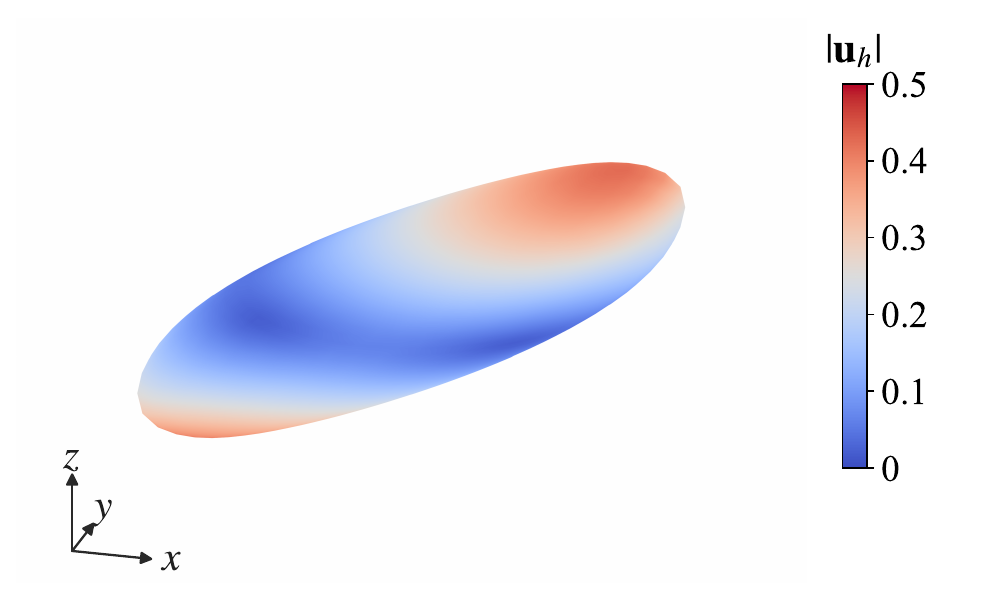}}
	\caption{Bubble deformation in 3D shear flow.}
	\label{fig:num-shear-3d-evolution}
\end{figure}

\Needspace{4\baselineskip}
\subsection{Rayleigh--Taylor instability under magnetic field in 3D}
\label{sec:num-rt-3d}
The 3D
Rayleigh--Taylor instability under a uniform magnetic field is considered in this example.
A heavy fluid initially overlies a light fluid in
$\domain=(0,1)^2\times(-1,1)$, separated by the planar interface
$\interface(0)=\{(x,y,z)\in\domain:z=0\}$. The initial velocity perturbation is given by
\[
\vel^0
=0.02
\begin{pmatrix}
	\dfrac{F'(z)}{4\pi}\sin(2\pi x)\cos(2\pi y)\\[2mm]
	\dfrac{F'(z)}{4\pi}\cos(2\pi x)\sin(2\pi y)\\[2mm]
	-F(z)\cos(2\pi x)\cos(2\pi y)
\end{pmatrix},
\]
where
$
F(z):=e^{-2\pi z^2}
-e^{-2\pi}z^4\bigl[(3+2\pi)-(2+2\pi)z^2\bigr].
$
The physical parameters are
\[
\begin{aligned}
	&(\density_-,\density_+)=(0.5,1),\quad
	(\visc_-,\visc_+)=(2.5\times10^{-6},10^{-5}),\quad
	(\cond_-,\cond_+)=(0.1,1),\\
	&\surften=10^{-3},
	\quad \alpha=80,
	\quad\magfield=(0,\sqrt{0.1},0)^\top,
	\quad\force=(0,0,-0.98)^\top.
\end{aligned}
\]
All outer boundaries are impermeable and electrically
insulating, with no-slip conditions on the top and
bottom walls and free-slip conditions on the four
lateral walls.
The contact-line motion is governed by the dynamic
contact-angle condition in
Section~\ref{subsec:fd-moving-contact-line}, with
$
\theta_Y=92^\circ,$ and
$\xi=5\times10^{-5}.
$
With \(\tau=0.005\) and \(T=3.4\), the mesh initially consists of 51608 tetrahedra and 3200 interface triangles.

As the interface stretches and its area increases,
adaptive remeshing is employed to maintain adequate
interface resolution and mesh quality in this simulation.
The interface is remeshed using Gmsh's discrete-surface
reparametrization framework
\cite{Beaufort2020DiscreteSurface},
with local target sizes adapted to control geometric
deviations, following the refinement principle in
\cite{ChengEtAl2019Remeshing}.
A constrained minimum-norm correction restores the
phase volume after remeshing, drawing on the
volume-preserving correction approach of
\cite{Kuprat2001VolumeSmoothing}.
The two-sided Pompeiu--Hausdorff distance is evaluated
using the method of \cite{SachtJacobson2024Hausdorff}.
The remeshing triggers and acceptance criteria are
summarized in Table~\ref{tab:rt3d-remeshing}, where
$q_T=4\sqrt{3}|T|/\sum_{i=1}^{3}\ell_i^2$
measures the quality of an interface triangle $T$,
with $|T|$ and $\ell_i$ denoting its area and edge lengths,
respectively.
Here, $A$ denotes the current interface area and
$h_\Gamma$ the local target interface mesh size.
The reference area $A_{\mathrm{ref}}$ is set to the
interface area at initialization and after each
accepted remeshing.

Figure~\ref{fig:num-rt-3d-evolution} shows that the initially planar interface develops rising lobes and descending
fingers, with increasingly pronounced deformation over time.
The final mesh contains $210400$ tetrahedra and $36524$ interface
triangles. 
The absolute relative volume loss does not exceed $7\times10^{-13}$ up to $t=3.4$. For the velocity and current density obtained from the coupled solves, the divergence norms remain below $4\times10^{-15}$ and $4\times10^{-16}$, respectively.

\begin{figure}[!htbp]
\centering
\subfloat[$t=0$]{\includegraphics[width=0.31\textwidth,trim=28bp 16bp 15bp 26bp,clip]
{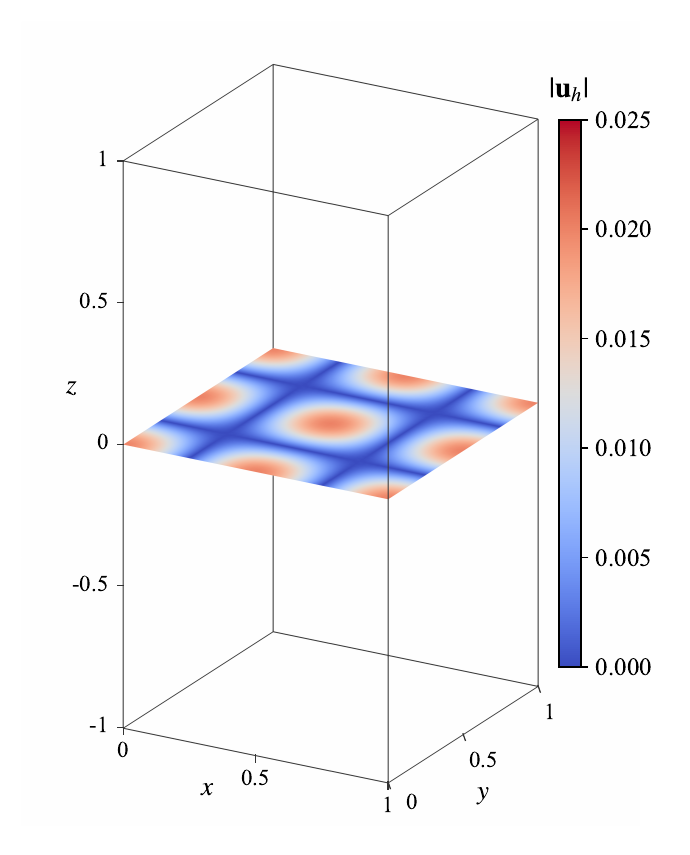}}%
\hspace{0.015\textwidth}%
\subfloat[$t=1$]{\includegraphics[width=0.31\textwidth,trim=28bp 16bp 15bp 26bp,clip]
{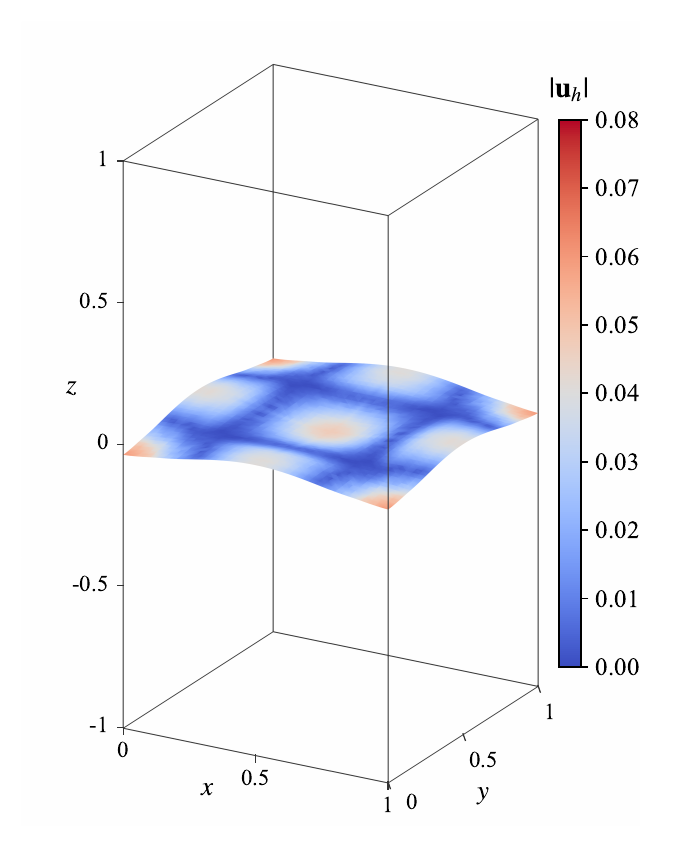}}%
\hspace{0.015\textwidth}%
\subfloat[$t=2$]{\includegraphics[width=0.31\textwidth,trim=28bp 16bp 15bp 26bp,clip]
{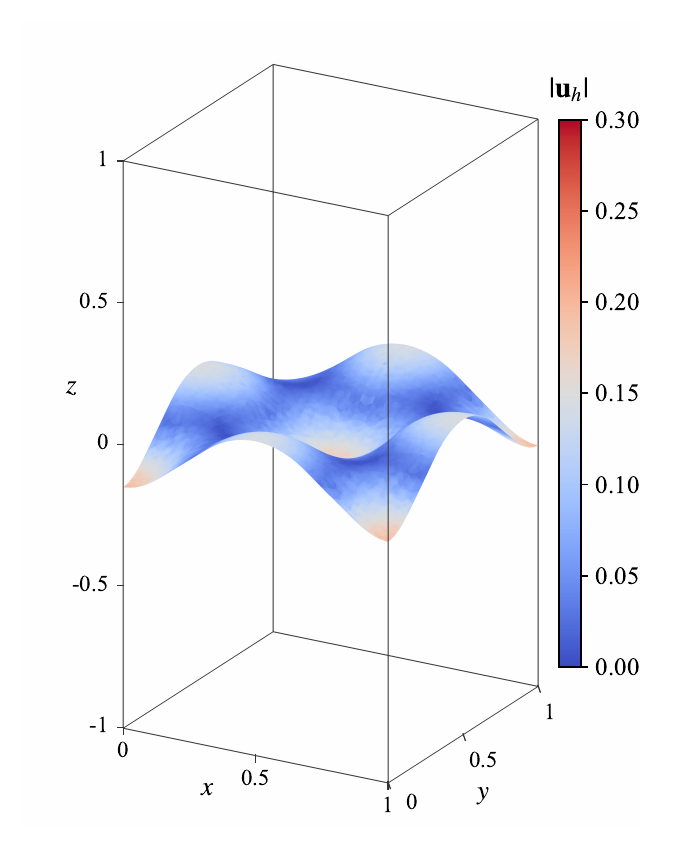}}
\par\medskip
\subfloat[$t=2.5$]{\includegraphics[width=0.31\textwidth,trim=28bp 16bp 15bp 26bp,clip]
{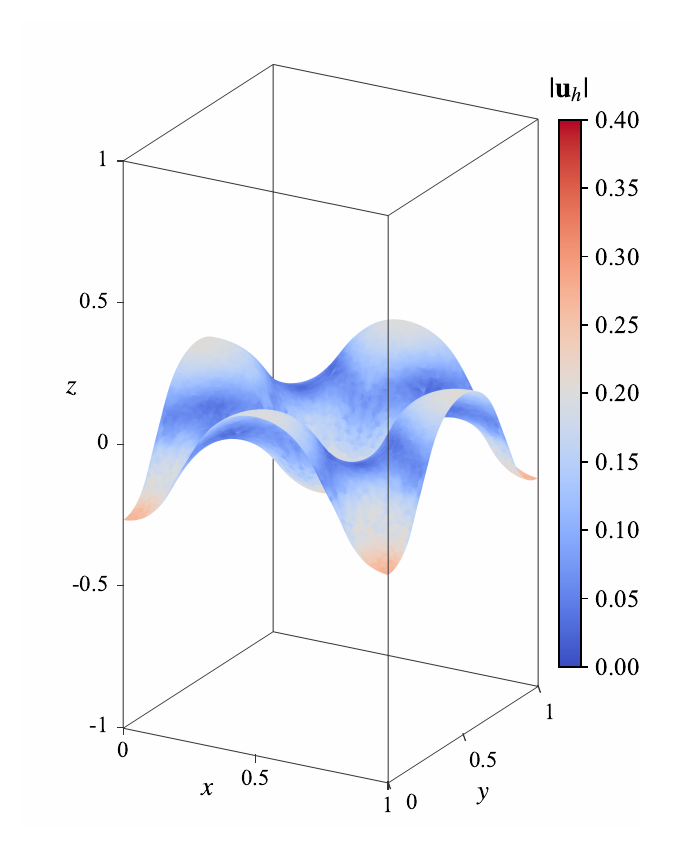}}%
\hspace{0.015\textwidth}%
\subfloat[$t=3$]{\includegraphics[width=0.31\textwidth,trim=28bp 16bp 15bp 26bp,clip]
{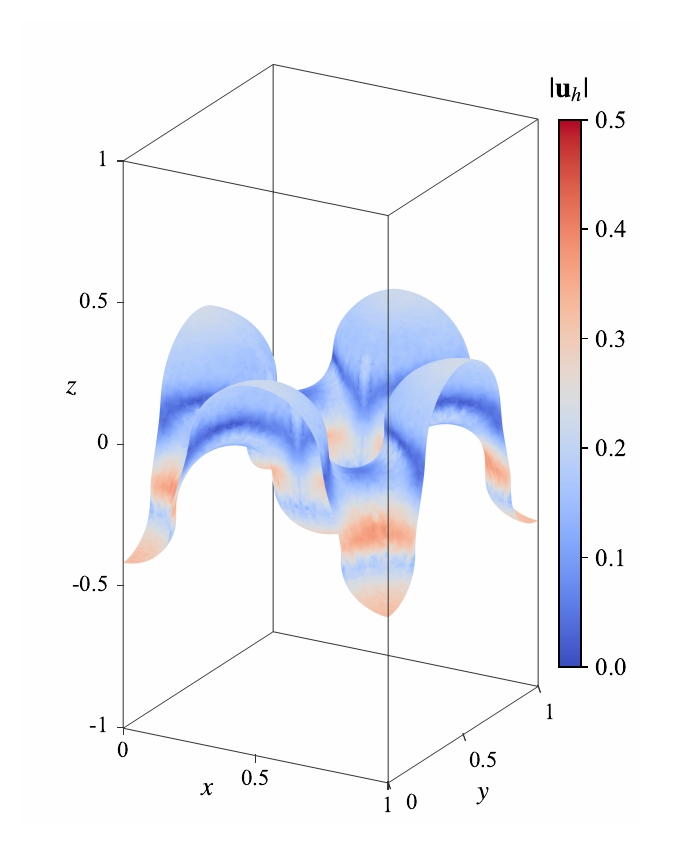}}%
\hspace{0.015\textwidth}%
\subfloat[$t=3.4$]{\includegraphics[width=0.31\textwidth,trim=28bp 16bp 15bp 26bp,clip]
{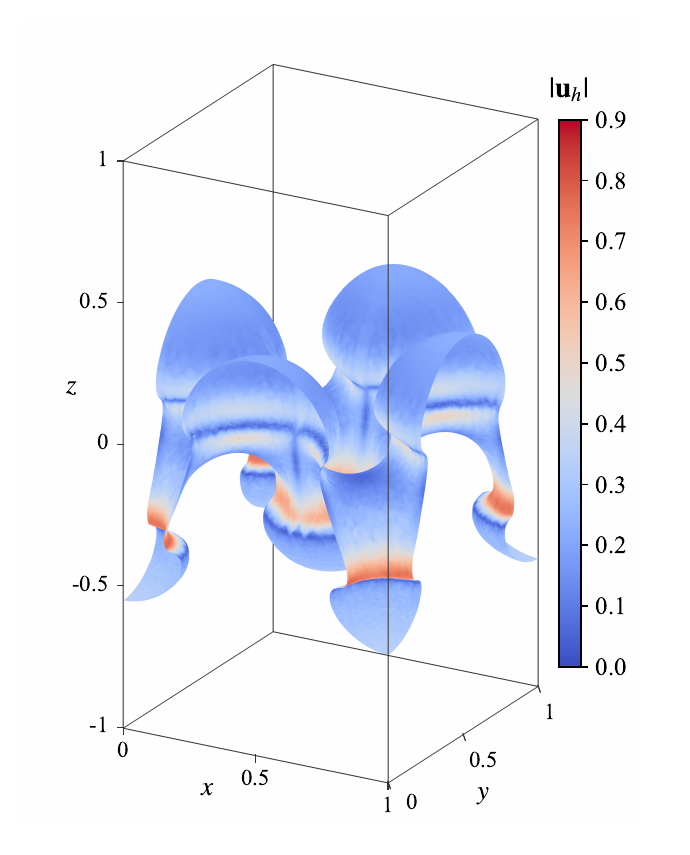}}
\caption{The interface evolution for the Rayleigh--Taylor instability in 3D.}
\label{fig:num-rt-3d-evolution}
\end{figure}

\begin{table}[!htbp]
	\centering
	\small
	\caption{Mesh regeneration and interface redistribution
		criteria for the 3D Rayleigh--Taylor test.}
	\label{tab:rt3d-remeshing}
	\renewcommand{\arraystretch}{1.0}
	\begin{tabular}{ll}
		\hline
		Quantity & Criterion \\
		\hline
		\multicolumn{2}{l}{\emph{Remeshing triggers}} \\
		Minimum tetrahedron quality
		& $\min_K r(K)/\bar r(K)<0.005$ \\
		Minimum single-step ALE Jacobian determinant
		& $J_{\min}<0.5$ \\
		99th percentile of interface edge lengths
		& $\ell_{99}>0.03625$ \\
		First percentile of interface triangle quality
		& $q_{01}<0.55$ \\
		Coefficient of variation of interface edge lengths
		& $\operatorname{std}(\ell)/\operatorname{mean}(\ell)>0.35$ \\
		Interface area growth (optional trigger)
		& $A/A_{\mathrm{ref}}>1.03$ \\
		\hline
		\multicolumn{2}{l}{\emph{Interface redistribution}} \\
		Adaptive target size
		& $0.01\leq h_\Gamma\leq0.025$ \\
		Two-sided geometric distance
		& $\leq10^{-3}$ \\
		Relative area change
		& $\leq10^{-3}$ \\
		Relative phase-volume change
		& $\leq10^{-12}$ \\
		Minimum and first-percentile triangle quality
		& $q_{\min}\geq0.35,\quad q_{01}\geq0.65$ \\
		Minimum triangle angle
		& $\geq15^\circ$ \\
		\hline
	\end{tabular}
\end{table}

\setcounter{topnumber}{\NumericalTopNumber}
\setcounter{bottomnumber}{\NumericalBottomNumber}
\setcounter{totalnumber}{\NumericalTotalNumber}
\endgroup

\section{Conclusions}
\label{sec:conclusions}

The proposed ALE finite element scheme, built on a Piola-type ALE mapping and divergence-conforming \(\bm H(\mathrm{div})\) spaces, exactly preserves phase volumes, mass, and charge for two-phase IMHD with unmatched densities and surface tension and obeys a discrete energy inequality. The geometric terms arising from the Piola mapping are incorporated into the time discretization so that the density-weighted kinetic-energy balance is retained, and the time-weighted normal in the interface update yields exact phase-volume conservation. The time approximations are shown to be consistent on the discrete ALE geometry, and unconditional energy stability is established for the fully discrete scheme. Numerical experiments demonstrate the conservation and energy estimates and reproduce the benchmark interface dynamics. However, the current velocity transfer during remeshing
does not
guarantee discrete incompressibility or preservation
of the discrete energy inequality.
Future work will focus on the transfer of
$\bm H(\mathrm{div})$-conforming fields during remeshing,
with particular attention to preserving the
divergence-free constraint.

\section*{Acknowledgements}
This work is partly supported by the National Natural Science Foundation of China (12471392,12571434).


\begin{thebibliography}{99}
\bibitem{YuZhu2008}
H. Yu and M. Zhu,
\emph{Numerical simulation of the effects of electromagnetic
	brake and argon gas injection on the three-dimensional
	multiphase flow and heat transfer in slab continuous
	casting mold},
ISIJ Int. 48 (2008), 584--591.

\bibitem{WangEtAl2020Aluminium}
F. Wang, Q. Zhang, W. Liu, Y. Yang and Z. Wang,
\emph{Impact of local cathode electrical cut-off on
	bath--metal two-phase flow in an aluminum reduction cell},
Metals 10 (2020), 110.

\bibitem{WeberEtAl2017}
N. Weber, P. Beckstein, V. Galindo, W. Herreman,
C. Nore, F. Stefani and T. Weier,
\emph{Metal pad roll instability in liquid metal batteries},
Magnetohydrodynamics 53 (2017), 129--140.

\bibitem{FreeMHD2025}
B. Wynne, F. Saenz, J. Al-Salami, Y. Xu,
Z. Sun, C. Hu, K. Hanada and E. Kolemen,
\emph{FreeMHD: Validation and verification of the
	open-source, multi-domain, multi-phase solver
	for electrically conductive flows},
Phys. Plasmas 32 (2025), 013907.

\bibitem{WangZhang2024}
X. Wang and X. Zhang,
\emph{Decoupled, linear, unconditionally energy
	stable and charge-conservative finite element
	method for an inductionless magnetohydrodynamic
	phase-field model},
Math. Comput. Simul. 215 (2024), 607--627.

\bibitem{XuChenZhang2026}
Q. Xu, C. Chen and T. Zhang,
\emph{A second-order, stabilized, unconditional
	energy stable and physics-preserving splitting
	scheme for the two-phase inductionless MHD flows},
Appl. Math. Lett. 177 (2026), 109899.

\bibitem{XuZhangChen2027}
Q. Xu, T. Zhang and C. Chen,
\emph{Fully decoupled, unconditional energy stable
	and physics-preserving schemes for the two-phase
	inductionless MHD flows},
J. Comput. Appl. Math. 489 (2027), 117818.

\bibitem{WangLiXiaXu2025}
J. Wang, M. Li, Z. Xia and L. Xu,
\emph{Mathematical modeling and simulation of two-phase
	magnetohydrodynamic flows at low magnetic Reynolds numbers},
arXiv:2507.14518v1 (2025).

\bibitem{JanodetEtAl2025}
R. Janodet, B. van Wachem and F. Denner,
\emph{A fully-coupled algorithm with implicit surface
	tension treatment for interfacial flows with large
	density ratios},
J. Comput. Phys. 520 (2025), 113520.

\bibitem{ChenEtAl2026PhaseField}
J.-W. Chen, C.-Y. Zhang, H.-R. Liu and H. Ding,
\emph{Improved phase field model for two-phase
	incompressible flows: Sharp interface limit,
	universal mobility and surface tension calculation},
J. Comput. Phys. 549 (2026), 114638.

\bibitem{Popinet2018SurfaceTension}
S. Popinet,
\emph{Numerical models of surface tension},
Annu. Rev. Fluid Mech. 50 (2018), 49--75.

\bibitem{DohertyEtAl2026}
W. Doherty, T. N. Phillips, M. Uhlmann and Z. Xie,
\emph{Interface normal and curvature calculation
	for the conservative level set method},
J. Comput. Phys. 547 (2026), 114555.

\bibitem{GarckeNuernbergZhao2024Axisymmetric}
H. Garcke, R. N\"urnberg and Q. Zhao,
\emph{Arbitrary Lagrangian--Eulerian finite element
	approximations for axisymmetric two-phase flow},
Comput. Math. Appl. 155 (2024), 209--223.

\bibitem{DuanLiYang2022}
B. Duan, B. Li and Z. Yang,
\emph{An energy diminishing arbitrary
	Lagrangian--Eulerian finite element method
	for two-phase Navier--Stokes flow},
J. Comput. Phys. 461 (2022), 111215.

\bibitem{LiXiaYang2023}
B. Li, Y. Xia and Z. Yang,
\emph{Optimal convergence of arbitrary Lagrangian--Eulerian
	iso-parametric finite element methods for parabolic equations
	in an evolving domain},
IMA J. Numer. Anal. 43 (2023), 501--534.

\bibitem{LiMaQiu2026}
B. Li, S. Ma and W. Qiu,
\emph{Optimal convergence of the arbitrary Lagrangian--Eulerian
	interface tracking method for two-phase Navier--Stokes flow
	without surface tension},
IMA J. Numer. Anal. 46 (2026), 51--89.

\bibitem{ZhaoRen2020ContactLine}
Q. Zhao and W. Ren,
\emph{An energy-stable finite element method for the simulation
	of moving contact lines in two-phase flows},
J. Comput. Phys. 417 (2020), 109582.

\bibitem{HuLeiLiTang2026}
J. Hu, N. Lei, B. Li and R. Tang,
\emph{Energy dissipating ALE-MDR method for Navier--Stokes
	free boundary problems with moving contact line},
SIAM J. Sci. Comput. 48 (2026), A1284--A1311.

\bibitem{LeiZhengZhu2026}
N. Lei, W. Zheng and N. Zhu,
\emph{An energy-stable ALE-FEM with compensated tangential
	velocity for Navier--Stokes free-boundary flows},
arXiv:2610.09301 (2026).

\bibitem{GerbeauEtAl2004Aluminium}
J.-F. Gerbeau, T. Leli\`evre and C. Le Bris,
\emph{Modeling and simulation of the industrial
	production of aluminium: the nonlinear approach},
Comput. Fluids 33 (2004), 801--814.

\bibitem{FlueckEtAl2010}
M. Flueck, A. Janka, C. Laurent, M. Picasso,
J. Rappaz and G. Steiner,
\emph{Some mathematical and numerical aspects
	in aluminum production},
J. Sci. Comput. 43 (2010), 313--325.

\bibitem{RigholtEtAl2016}
B. W. Righolt, S. Kenjere\v{s}, R. Kalter,
M. J. Tummers and C. R. Kleijn,
\emph{Analytical solutions of one-way coupled
	magnetohydrodynamic free surface flow},
Appl. Math. Model. 40 (2016), 2577--2592.

\bibitem{GarciaMichelenaEtAl2025}
P. Garcia-Michelena, E. Ruiz-Reina, O. Gordo-Burgoa,
N. Herrero-Dorca and X. Chamorro,
\emph{Numerical simulation of free surface deformation
	and melt stirring in induction melting using ALE
	and level set methods},
Materials 18 (2025), 199.

\bibitem{WangXiaXuYang2026Ferrofluid}
J. Wang, Z. Xia, L. Xu and Z. Yang,
\emph{Sharp interface modeling and simulations of two-phase
	ferrofluid flows},
J. Comput. Phys. 547 (2026), 114542.

\bibitem{OwkesDesjardins2017}
M. Owkes and O. Desjardins,
\emph{A mass and momentum conserving unsplit
	semi-Lagrangian framework for simulating multiphase flows},
J. Comput. Phys. 332 (2017), 21--46.

\bibitem{ZhaoRenZhang2021Surfactants}
Q. Zhao, W. Ren and Z. Zhang,
\emph{A thermodynamically consistent model and its
	conservative numerical approximation for moving
	contact lines with soluble surfactants},
Comput. Methods Appl. Mech. Engrg.
385 (2021), 114033.

\bibitem{GarckeNuernbergZhao2023}
H. Garcke, R. N\"urnberg and Q. Zhao,
\emph{Structure-preserving discretizations of two-phase Navier--Stokes
flow using fitted and unfitted approaches},
J. Comput. Phys. 489 (2023), 112276.

\bibitem{ShiXuZhangZhao2026}
W. Shi, S. Xu, Z. Zhang and Q. Zhao,
\emph{Thermodynamically consistent modeling and stable
	ALE approximations of reactive semi-permeable interfaces},
Comput. Methods Appl. Mech. Engrg.
448 (2026), 118512.

\bibitem{GarckeTrautweinZhang2026}
H. Garcke, D. Trautwein and G. Zhang,
\emph{Structure-preserving parametric finite element
	methods for two-phase Stokes flow based on
	Lagrange multiplier approaches},
J. Comput. Phys. 560 (2026), 114922.

\bibitem{GarckeNuernbergZhao2026Biomembranes}
H. Garcke, R. N\"urnberg and Q. Zhao,
\emph{A unified energy-stable finite element approximation
	for evolving fluidic biomembranes},
arXiv:2607.05998 (2026).

\bibitem{GuventurkSahin2026}
C. Guventurk and M. Sahin,
\emph{An exact mass-conserving arbitrary
	Lagrangian--Eulerian framework for viscoelastic
	multiphase fluid flows},
J. Comput. Phys. 552 (2026), 114695.

\bibitem{Fu2020ALEHDG}
G. Fu,
\emph{Arbitrary Lagrangian--Eulerian hybridizable
	discontinuous Galerkin methods for incompressible flow
	with moving boundaries and interfaces},
Comput. Methods Appl. Mech. Engrg.
367 (2020), 113158.

\bibitem{LiSuZhangZheng2026}
L. Li, H. Su, H. Zhang and W. Zheng,
\emph{A divergence-free parametric finite element
	method for 3D Stokes equations on curved domains},
CSIAM Trans. Appl. Math.
(2026), published online.

\bibitem{NeilanOlshanskiiVonWahl2026}
M. Neilan, M. Olshanskii and H. von Wahl,
\emph{An unfitted divergence-free higher order
	finite element method for the Stokes problem},
Math. Comput. (2026), published online.

\bibitem{LiuXie2026}
S. Liu and X. Xie,
\emph{Stability analysis of monolithic globally
	divergence-free ALE-HDG methods for
	fluid--structure interaction},
arXiv:2603.27594 (2026).

\bibitem{MaoXi2026}
S. Mao and R. Xi,
\emph{A structure-preserving, helicity-conserving
	high-order ALE finite element method for
	compressible ideal MHD systems},
SIAM J. Sci. Comput.
48 (2026), A1338--A1366.

\bibitem{LiSongSuZhang2026}
L. Li, B. Song, H. Su and J. Zhang,
\emph{High-order energy-stable and charge-conservative
	Lagrangian FEM for 3D incompressible inductionless
	MHD equations with variable density},
arXiv:2608.10487 (2026).

\bibitem{RognesKirbyLogg2009}
M. E. Rognes, R. C. Kirby and A. Logg,
\emph{Efficient assembly of $H(\mathrm{div})$ and
	$H(\mathrm{curl})$ conforming finite elements},
SIAM J. Sci. Comput. 31 (2009), 4130--4151.

\bibitem{BGNNavierStokes}
J. W. Barrett, H. Garcke and R. N\"urnberg,
\emph{A stable parametric finite element discretization of two-phase
Navier--Stokes flow}, J. Sci. Comput. 63 (2015), 78--117.

\bibitem{WarburtonHesthaven2003}
T. Warburton and J. S. Hesthaven,
\emph{On the constants in hp-finite element trace inverse inequalities},
Comput. Methods Appl. Mech. Engrg. 192 (2003), 2765--2773.

\bibitem{Beaufort2020DiscreteSurface}
P.-A. Beaufort, C. Geuzaine and J.-F. Remacle,
\emph{Automatic surface mesh generation for discrete models:
	A complete and automatic pipeline based on reparametrization},
J. Comput. Phys. 417 (2020), 109575.

\bibitem{ChengEtAl2019Remeshing}
X.-X. Cheng, X.-M. Fu, C. Zhang and S. Chai,
\emph{Practical error-bounded remeshing by adaptive refinement},
Comput. Graph. 82 (2019), 163--173.

\bibitem{Kuprat2001VolumeSmoothing}
A. Kuprat, A. Khamayseh, D. George and L. Larkey,
\emph{Volume conserving smoothing for piecewise linear
	curves, surfaces, and triple lines},
J. Comput. Phys. 172 (2001), 99--118.

\bibitem{SachtJacobson2024Hausdorff}
L. Sacht and A. Jacobson,
\emph{Cascading upper bounds for triangle soup
	Pompeiu--Hausdorff distance},
Comput. Graph. Forum 43 (2024), e15129.

\bibitem{LanSun2021}
R. Lan and P. Sun,
\emph{A novel arbitrary Lagrangian--Eulerian finite element
	method for a parabolic/mixed parabolic moving interface problem},
J. Comput. Appl. Math. 383 (2021), 113125.

\bibitem{CharrierMaySchnepp2017}
D. E. Charrier, D. A. May and S. M. Schnepp,
\emph{Symmetric interior penalty discontinuous Galerkin
	discretizations and block preconditioning for heterogeneous
	Stokes flow},
SIAM J. Sci. Comput. 39 (2017), B1021--B1042.
\end{thebibliography}
\end{document}